\documentclass[a4paper,11pt]{article}
\usepackage{amsmath,amssymb,amsthm}

\makeatletter
\def\ps@paper{%
  \def\@oddhead{\vbox{\hbox to\textwidth{\small\sffamily
    Invariants of matrix mutations\hfil Arbitrary rank\enspace / \enspace 009}
    \vskip 3pt\hrule height .25pt}}%
  \let\@evenhead\@oddhead
  \def\@oddfoot{\hfil\thepage\hfil}\let\@evenfoot\@oddfoot}
\makeatother
\newcommand{\Needspace}[1]{\par\ifdim\dimexpr\pagegoal-\pagetotal\relax<#1\relax\newpage\fi}
\newcommand{\toprule}{\noalign{\hrule height .7pt\vskip 3pt}}
\newcommand{\midrule}{\noalign{\vskip 2pt\hrule height .35pt\vskip 2pt}}
\newcommand{\bottomrule}{\noalign{\vskip 3pt\hrule height .7pt}}

\newtheoremstyle{paper}{7pt}{4pt}{\normalfont}{}{\bfseries}{.}{.45em}{}
\theoremstyle{paper}
\newtheorem{thm}{Theorem}[section]
\newtheorem{lem}[thm]{Lemma}
\newtheorem{defn}{Definition}
\newtheorem{cor}[thm]{Corollary}
\newtheorem{rem}{Remark}
\newcommand{\R}{\mathbb R}
\newcommand{\tr}{^{\mathsf T}}
\newcommand{\Pf}{\operatorname{Pf}}
\newcommand{\Int}{\operatorname{int}}
\newcommand{\pos}[1]{[#1]^+}
\newcommand{\SO}{\mathrm{SO}}
\newcommand{\A}{\mathcal A_n}

\newcommand{\id}{\mathrm{id}}
\newcommand{\Diag}{\operatorname{Diag}}
\newcommand{\Bpair}[1]{{B_1^{(#1)}}}
\newcommand{\vv}{\mathbf v}
\newcommand{\matU}{U_{\vv}}
\newcommand{\Eq}[1]{\eqref{#1}}
\newif\iflinks
\IfFileExists{hyperref.sty}{\linkstrue}{\linksfalse}
\iflinks
  \usepackage[bookmarksnumbered=true,hidelinks]{hyperref}
  \hypersetup{pdftitle={Piecewise Polynomial Invariants of Matrix Mutations of Arbitrary Rank},
    pdfsubject={Returns, pair rings, and the classification of branches. Version 009}}
\else
  \newcommand{\href}[2]{#2}
  \newcommand{\texorpdfstring}[2]{#1}
\fi
\begin{document}
\title{The description of the invariants of skew-symmetric arbitrary size matrix under cluster mutations.}
\author{G.~Chelnokov {\small\tt grishabenruven@yandex.ru }
 }

\date{}
\maketitle \maketitle

\begin{abstract}
See  Theorem 1.1. for the main result. Furthermore, an extension, based on the additional assumption that all the pieces are semi-algebraic is proved in the appendix.

\end{abstract}

\section{Statement of the main result}
The main result of this paper is, in essence, a generalization of a result by the same author, originally obtained for $4\times 4$ matrices, to the case of arbitrary size (\cite{Ch}). In the present paper we consider matrices of size $n\ge3$. We describe the polynomials that can occur as branches
of an invariant and the relations between branches on different pieces. 

\begin{defn}[The space of matrices and the mutation map]\label{def:mutation}
Let $\A$ be the space of real skew-symmetric matrices $X=(x_{ij})_{1\le i,j\le n}$, and let
$A_n=\R[x_{ij}:1\le i<j\le n]$ be its polynomial ring. Write $X_I$ for the principal submatrix
indexed by $I$, in the original order unless otherwise specified, $X\tr$ for the transpose of
$X$, and $I_q$ for the identity matrix of size $q$. We write $\pos{x}=\max(x,0)$. For matrices
and vectors, we take the positive part and the absolute value entrywise.
The \emph{cluster mutation} $\mu_k\colon\A\to\A$, introduced by Fomin and
Zelevinsky~\cite{FZ}, sends $X$ to $X'=(x'_{ij})$ according to the rule
\begin{equation}\label{mutation}
x'_{ij}=
\begin{cases}
-x_{ij},& i=k\ \text{or}\ j=k,\\
x_{ij}+\pos{x_{ik}}\pos{x_{kj}}-\pos{-x_{ik}}\pos{-x_{kj}},&i,j\ne k .
\end{cases}
\end{equation}
\end{defn}
\begin{defn}[Orientations and vortices]\label{def:arrows}
A matrix $X$ with no zero off-diagonal entries determines an orientation of the complete graph
on the vertices $1,\ldots,n$. Throughout this paper, $\boldsymbol{i\to j}$ means
$\boldsymbol{x_{ij}>0}$. For a complete orientation $\Gamma$, write $O_\Gamma$ for the open
orthant of matrices with these signs. A \emph{vortex} consists of four vertices, three forming
a directed triangle and the fourth a common source or sink with respect to that triangle.
\end{defn}
We say that a piece $S$ contains a vortex if the orientation $\Gamma(S)$ of its interior
contains one. Subsection~\ref{sec:defs} gives precise definitions of partitions, branches,
invariants, the transition graph, and two-colorings.

\begin{thm}[Classification of branches]\label{main}
Let $\mathcal S$ be an admissible partition of $\A$, and let $F$ be a piecewise polynomial
invariant with branches $P_S$ on the pieces $S\in\mathcal S$. Put $m=\lfloor n/2\rfloor$. For
every connected component $I$ of the transition graph and every $S\in I$, the polynomial $P_S$
belongs to the ring in the corresponding cell of the following table. Here $\pi$ is the
Pfaffian and $c_r=c_{r,\Gamma(S)}$ are the coefficients of the determinant in
Definition~\ref{def:U}.
\par\smallskip{\centering\renewcommand{\arraystretch}{1.15}
\begin{tabular}{@{}lcc@{}}
\toprule
Component $I$ & $n=2m+1$ & $n=2m$\\
\midrule
All pieces are vortex-free & $\R[c_1,\ldots,c_m]$ & $\R[c_1,\ldots,c_{m-1},\pi]$\\
Some piece contains a vortex & $\R$ & $\R[\pi]$\\
\bottomrule
\end{tabular}\par}\smallskip
For each $S\in I$, let $\mathbf c_S$ be the list of coefficients $c_r$ in the corresponding
cell, in increasing order of $r$. This list is empty in the second row. When $n$ is even, fix
a two-coloring $\ell$ of the component whenever one exists.

For each component $I$ there is a \emph{single} polynomial $R_I$ such that the following
identities hold in $A_n$ for every $S\in I$. For odd $n$ we have $P_S=R_I(\mathbf c_S)$, and
for even $n$ we have
\[
\begin{array}{ll}
 P_S=R_I((-1)^{\ell(S)}\pi,\mathbf c_S),
    &\text{if $I$ admits a two-coloring},\\[2pt]
 P_S=R_I(\pi^2,\mathbf c_S),
    &\text{if $I$ admits no two-coloring}.
\end{array}
\]
\end{thm}

\subsection{Generators and the proper cyclic order}\label{sec:coeff}
\begin{defn}[The Pfaffian and proper cyclic orders]\label{def:order}
For even $n$, let $\pi(X)$ denote the Pfaffian of $X$ in the original vertex numbering. A
cyclic order of the vertices of an orientation $\Gamma$ is \emph{proper} if, for every path
$a\to b\to c$, the three vertices occur on the circle in the order $(a,b,c)$.

\end{defn}
\Needspace{10\baselineskip}
\begin{defn}[The matrix $U$ and the generators $c_{r,\Gamma}$]\label{def:U}
Given a cyclic order, choose a starting vertex and list the vertices in order from that
vertex. We call the resulting list $\vv=(v_1,\ldots,v_n)$ a \emph{cut}. For any such list and
any $X\in\A$, define the matrix $U_{\vv}(X)$ in the original row and column numbering by
\[
  \bigl(U_{\vv}(X)\bigr)_{v_a v_b}=
  \begin{cases}
     -x_{v_a v_b},&a<b,\\
     1,&a=b,\\
     0,&a>b.
  \end{cases}
\]
In the order $\vv$, this matrix is upper triangular. Now suppose that the complete orientation
$\Gamma$ is vortex-free. Choose any cut $\vv$ of its unique proper cyclic order
(Lemma~\ref{order}) and set
\begin{equation}\label{chi}
 \chi_\Gamma(t,X)=\det\bigl(\matU(X)+t\matU(X)\tr\bigr)
       =\sum_{r=0}^n c_{r,\Gamma}(X)\,t^r .
\end{equation}
The matrix $\matU(X)$ depends on the cut. The independence of $\chi_\Gamma(t,X)$ from the cut
is proved in Lemma~\ref{cut}. Each coefficient $c_{r,\Gamma}$ is defined on all of $\A$,
including points outside $O_\Gamma$.
\end{defn}

\subsection{Pieces, branches, and the transition graph}\label{sec:defs}

\begin{defn}[Admissible partitions]\label{pieces}
Let $\Int S$ denote the interior of $S$ in $\A$. A finite partition $\mathcal S$ of $\A$ into
nonempty sets $S$ is \emph{admissible} if, for each $S$,
\[
 S\subseteq\overline{\Int S},\qquad \Int S\subseteq O_{\Gamma(S)}
\]
for some orientation $\Gamma(S)$. We call the sets $S$ \emph{pieces}. A piece satisfying the
first condition is called \emph{good}.
\end{defn}

\Needspace{4\baselineskip}
\begin{lem}[Refinement by orthants]\label{refinement}
Let $\mathcal S$ be a finite partition of $\A$ into good pieces in the sense of
Definition~\ref{pieces}. There exists a finite admissible partition $\mathcal S'$ such that
every piece $S'\in\mathcal S'$ lies in some $S\in\mathcal S$.
\end{lem}
\begin{proof}
For each $S\in\mathcal S$, consider the nonempty sets $V_\Gamma=\Int S\cap O_\Gamma$. Their
finite union is dense in $\Int S$, so their closures $\overline{V_\Gamma}$ cover $S$. Assign
each remaining point of $S$ to one of the sets $V_\Gamma$ whose closure contains it. The
resulting piece $S_\Gamma$ lies between $V_\Gamma$ and $\overline{V_\Gamma}$. Its interior is
$V_\Gamma$. Indeed, its interior is contained in both $\Int S$ and
$\Int\overline{O_\Gamma}=O_\Gamma$, and the open set $V_\Gamma$ lies entirely in $S_\Gamma$.
The refinement thus satisfies both conditions of Definition~\ref{pieces}.
\end{proof}

\begin{defn}[Piecewise polynomials and their branches]\label{branches}
Assign to each piece $S$ of an admissible partition $\mathcal S$ a polynomial
$P_S\in\R[x_{ab}:a<b]$. We call the function $F$ defined by $F(X)=P_S(X)$ for $X\in S$ a
\emph{piecewise polynomial} and $P_S$ its \emph{branch} on $S$. Each branch is a polynomial on
the whole space $\A$. When refining the partition as in Lemma~\ref{refinement}, we assign to
all parts of $S$ the polynomial $P_S$.
\end{defn}

\begin{defn}[Invariants]\label{invariant}
A piecewise polynomial $F$ is an \emph{invariant} if $F(\mu_k X)=F(X)$ for all $X\in\A$ and
$1\le k\le n$.
\end{defn}

\Needspace{6\baselineskip}
\begin{defn}[The transition graph and two-colorings]\label{graph}
The vertices of the transition graph are the pieces of an admissible partition. An edge
labeled $k$ joins $S$ to $S'$ if the open set $\Int S\cap\mu_k^{-1}(\Int S')$ is nonempty. We
call such an edge an \emph{open transition} and write $S\xrightarrow{k}S'$. Since $\mu_k$ is
an involution, the graph is undirected. For a fixed $k$ there may be transitions from $S$ to
several pieces. A two-coloring of a component $I$ is a function $\ell:I\to\{0,1\}$ that takes
different values at the endpoints of every edge.
\end{defn}

\Needspace{9\baselineskip}
\begin{lem}[Interior points for all mutation sequences]\label{generic}
Let $\mathcal S$ be an admissible partition of $\A$ and let $S\in\mathcal S$. The set of
matrices $X$ with the following property is dense in $\Int S$. For every $q\ge0$ and every
choice of $k_1,\ldots,k_q\in\{1,\ldots,n\}$, the matrix
$\mu_{k_q}\circ\cdots\circ\mu_{k_1}(X)$ lies in the interior of some piece of the partition
and has no zero off-diagonal entries.
\end{lem}
\begin{proof}
By Definition~\ref{pieces}, the union $V$ of the interiors of the pieces is open and dense and
avoids the coordinate hyperplanes. Each mutation is a homeomorphism. Indeed,
formula~\Eq{mutation} is continuous, and repeating the mutation restores the signs of the
incident edges and subtracts the term added to each remaining entry. Thus the inverse image of
$V$ under any finite sequence of mutations is open and dense. There are only countably many
such sequences. By the Baire category theorem, the intersection of these inverse images is
dense in every nonempty open subset of $\Int S$.
\end{proof}

\Needspace{9\baselineskip}
\section{Open transitions and Pfaffians}\label{sec:trans}
\begin{defn}[The polynomial map of an orthant]\label{def:poly}
For a vertex $k$ and an orientation $\Gamma$, let $M_{\Gamma,k}\colon\A\to\A$ denote the
substitution obtained from~\Eq{mutation} by replacing each positive part by its polynomial
expression on $O_\Gamma$. The substitution is defined on all of $\A$.
\end{defn}

\begin{lem}[Transport of a branch by polynomial maps]\label{transport}
For each complete orientation $\Gamma$ and each vertex $k$, the substitution $M_{\Gamma,k}$ of
Definition~\ref{def:poly} is a polynomial automorphism of $\A$ and agrees with $\mu_k$ on
$\overline{O_\Gamma}$.

Let $F$ be a piecewise polynomial invariant on an admissible partition $\mathcal S$. For every
open transition $S\xrightarrow{k}S'$ of this partition we have, on all of $\A$,
\[
P_S=P_{S'}\circ M_{\Gamma(S),k}.
\]
For any path $S_0\xrightarrow{k_1}S_1\xrightarrow{k_2}\cdots\xrightarrow{k_m}S_m$ in the
transition graph we have
\[
 P_{S_0}=P_{S_m}\circ M_{\Gamma(S_{m-1}),k_m}\circ\cdots\circ M_{\Gamma(S_0),k_1}.
\]
\end{lem}
\begin{proof}
Fix the signs of the orthant in~\Eq{mutation}. The coordinates of the incident edges change
sign. To each remaining coordinate we add either a quadratic monomial in the incident
coordinates or zero. To invert this polynomial substitution, restore the signs of the incident
coordinates and subtract the added terms. Agreement with $\mu_k$ on the closure of the orthant
follows by continuity. On the nonempty open set in Definition~\ref{graph}, the two branches
agree after substitution by invariance of $F$. This equality extends to all of $\A$ as a
polynomial identity. Applying it successively along the edges of the path proves the last
assertion.
\end{proof}

\Needspace{4\baselineskip}
\begin{defn}[The mutation matrix]\label{def:E}
Let $e_1,\ldots,e_n$ be the standard basis \emph{columns} of $\R^n$. Thus $e_k\tr$ is a row,
$Xe_k$ is column $k$ of $X$, and $e_k\tr X$ is its row $k$. For $X\in\A$ and $1\le k\le n$,
put
\begin{equation}\label{matrixE}
 a_k=\pos{Xe_k},\qquad b_k=\pos{-Xe_k},\qquad
 E_k(X)=I_n+(a_k-2e_k)e_k\tr .
\end{equation}
In particular, $Xe_k=a_k-b_k$. The columns $a_k,b_k$ have disjoint supports.
\end{defn}

\begin{lem}[Matrix form of mutation]\label{matmut}
For any $X\in\A$ and any $k\in\{1,\ldots,n\}$, with $E=E_k(X)$ as in Definition~\ref{def:E},
we have
\begin{equation}\label{mutcong}
 \mu_k(X)=EXE\tr,\qquad \det E=-1 .
\end{equation}
\end{lem}
\begin{proof}
The matrix $E$ differs from $I_n$ only in column $k$, which equals $a_k-e_k$. Its $k$th
coordinate is $-1$, so $\det E=-1$. In $EXE\tr$, as in~\Eq{mutation}, the entries of row and
column $k$ change sign. For $i,j\ne k$ the term added to $x_{ij}$ is
\[
 \pos{x_{ik}}x_{kj}+x_{ik}\pos{-x_{kj}}
 =\pos{x_{ik}}\pos{x_{kj}}-\pos{-x_{ik}}\pos{-x_{kj}}.\qedhere
\]
\end{proof}

\begin{lem}[The sign of the Pfaffian and principal submatrices]\label{pf}
Let $X\in\A$, $1\le k\le n$, and $k\in I\subseteq\{1,\ldots,n\}$. Then
\[
 (\mu_k X)_I=\mu_k(X_I).
\]
On the right, the rows and columns of the submatrix are indexed by the elements of $I$. If
$|I|$ is even, then
\[
 \Pf\bigl((\mu_k X)_I\bigr)=-\Pf(X_I).
\]
In particular, for even $n$ we have $\pi(\mu_k X)=-\pi(X)$.
\end{lem}
\begin{proof}
The first equality follows from~\Eq{mutation}. For $i,j,k\in I$, all the entries on the right
of that formula belong to $X_I$. Apply Lemma~\ref{matmut} to $X_I$ and use the identity
$\Pf(E X_I E\tr)=\det(E)\Pf(X_I)$, which follows from the definition of the Pfaffian via the
top exterior power of a skew-symmetric form. Since the mutation matrix has determinant $-1$,
we obtain the second equality.
\end{proof}

\paragraph{Outline of the proof of Theorem~\ref{main}.}
Let $P_S$ be the branch of an invariant on a piece $S$. Choose $X\in\Int S$ as in
Lemma~\ref{generic} and fix any arrow $i\to j$ in $\Gamma(S)$. Let $Y(t)=(y_{ab}(t))$ be the
matrix obtained after the first $t$ mutations of the sequence $\mu_i,\mu_j,\mu_i,\ldots$
starting at $X$. Then $y_{ij}(t)=(-1)^t x_{ij}$. By Lemma~\ref{pf}, for each
$\nu\notin\{i,j\}$ we can compute the pair $(y_{i\nu}(t),y_{j\nu}(t))$ on the triple
$(i,j,\nu)$ alone. Once the intermediate signs are fixed, the pair $(x_{i\nu},x_{j\nu})$
undergoes a linear transformation whose coefficients depend only on $x_{ij}$. By the same
lemma, these pairs and the initial Pfaffians of the quadruples $(i,j,k,\ell)$ determine the
remaining entries.

We will find two even times $t_1<t_2$ such that $Y(t_1)$ and $Y(t_2)$ lie in the interior of
the same piece. For each $\nu\notin\{i,j\}$ we track the quadrant of the two-dimensional
vector whose coordinates are ordered as in Definition~\ref{def:step}. At times $t_1,t_2$ we
require each vector to have the same quadrant and the same parity of the number of exits from
quadrant III. Between these times the number of steps of type $H$ must be positive and the
same for all vectors (Definition~\ref{def:counts}). Comparing the two compositions of
mutations gives an identity for the \emph{original} branch $P_S$ (Lemma~\ref{return}).
Lemma~\ref{pair} describes the ring of solutions of this identity.

In Section~\ref{sec:rot} we show that polynomials in an intersection of such rings can be
compared by restricting them to a normal form. In Sections~\ref{sec:comp} and~\ref{sec:vortex}
we compute the intersection for the two types of orientations. In Section~\ref{sec:finish} we
transport the result along a connected component of the graph.

\section{Alternating mutations and synchronization}\label{sec:sync}
\begin{defn}[Coordinates after $t$ mutations]\label{def:Y}
Let $X\in\A$ and $x_{ij}>0$. For the sequence $\mu_i,\mu_j,\mu_i,\mu_j,\ldots$ we use the
following notation. Set $h=x_{ij}$ and $Y(0)=X$. Let $Y(t)=(y_{k\ell}(t))$ denote the matrix
after the first $t$ mutations in the sequence. We call the passage from $t$ to $t+1$ a
\emph{step}. For each $t\ge0$ define an ordered pair of vertices $(a_t,b_t)$ by
\[
(a_t,b_t)=
\begin{cases}(i,j),& t\ \text{even},\\ (j,i),&t\ \text{odd},\end{cases}
\qquad Y(t+1)=\mu_{a_t}(Y(t)).
\]
Thus $y_{ab}(0)=x_{ab}$. For $k,\ell\notin\{i,j\}$ with $k<\ell$, put
\begin{equation}\label{chart}
 \Pi_{k\ell}(t)=y_{ij}(t)y_{k\ell}(t)-y_{ik}(t)y_{j\ell}(t)+y_{i\ell}(t)y_{jk}(t).
\end{equation}
At $t=0$ we denote this quantity by $\Pi_{k\ell}$.
\end{defn}
The quantity $\Pi_{k\ell}(t)$ is the Pfaffian of the principal submatrix of $Y(t)$ in the
order $(i,j,k,\ell)$. By Lemma~\ref{pf} we have $\Pi_{k\ell}(t)=(-1)^t\Pi_{k\ell}$. Since
$y_{ij}(t)=(-1)^t h$ and $y_{a_tb_t}(t)=h$, it follows from~\Eq{chart} that
\begin{equation}\label{reconstruct}
 y_{k\ell}(t)=
 \frac{(-1)^t\Pi_{k\ell}+y_{ik}(t)y_{j\ell}(t)-y_{i\ell}(t)y_{jk}(t)}{(-1)^t h}.
\end{equation}
Thus, for any $t$, the entry $y_{k\ell}(t)$ can be recovered from the six initial entries
\[
 x_{ij},\quad x_{ik},\quad x_{i\ell},\quad x_{jk},\quad x_{j\ell},\quad x_{k\ell}
\]
and the five entries at time $t$
\[
 y_{ij}(t),\quad y_{ik}(t),\quad y_{i\ell}(t),\quad y_{jk}(t),\quad y_{j\ell}(t).
\]
Indeed, the first group determines $\Pi_{k\ell}$, and the second gives the denominator and
both products in the numerator of~\Eq{reconstruct}. Once the signs are fixed for the first $t$
steps, the result is polynomial in the initial entries. To see why $h$ cancels, substitute the
polynomial expressions for the four entries of rows $i,j$ into the numerator and formally set
$h=0$. By~\Eq{mutation}, at each step one of these rows changes sign and the other stays
fixed. Hence the determinant on columns $k,\ell$ acquires a factor of $(-1)^t$ and the entire
numerator vanishes. It is therefore divisible by $h$.

\begin{defn}[The column vector and the step matrices]\label{def:step}
In the notation of Definition~\ref{def:Y}, fix $\nu\notin\{i,j\}$. To describe a single step,
arrange the two coordinates in the order
\begin{equation}\label{zt}
 z_\nu(t)=\binom{y_{b_t\nu}(t)}{-y_{a_t\nu}(t)}
 =\begin{cases}
   (y_{j\nu}(t),-y_{i\nu}(t))^{\mathsf T},&t\ \text{even},\\
   (y_{i\nu}(t),-y_{j\nu}(t))^{\mathsf T},&t\ \text{odd}.
 \end{cases}
\end{equation}
Put
\[
 J=\begin{pmatrix}0&1\\-1&0\end{pmatrix},\qquad
 H=\begin{pmatrix}0&1\\-1&h\end{pmatrix}.
\]
\end{defn}
Since $y_{a_tb_t}(t)=h>0$, formula~\Eq{mutation} gives
\[
 \begin{aligned}
 y_{a_t\nu}(t+1)&=-y_{a_t\nu}(t),\\
 y_{b_t\nu}(t+1)&=y_{b_t\nu}(t)-h\pos{-y_{a_t\nu}(t)}.
 \end{aligned}
\]
Thus, using $b_{t+1}=a_t$ and $a_{t+1}=b_t$, we obtain
\[
 z_\nu(t+1)=
 \begin{pmatrix}
  -y_{a_t\nu}(t)\\
  -y_{b_t\nu}(t)+h\pos{-y_{a_t\nu}(t)}
 \end{pmatrix}.
\]
\begin{defn}[Step types, normalization, and counts]\label{def:counts}
Suppose that no matrix $Y(t)$ in Definition~\ref{def:Y} has a zero off-diagonal entry. For
each $\nu\notin\{i,j\}$, classify the step from $t$ to $t+1$ as follows. If $y_{a_t\nu}(t)<0$,
it is an \emph{$H$-step} and $z_\nu(t+1)=Hz_\nu(t)$. If $y_{a_t\nu}(t)>0$, it is a
\emph{$J$-step} and $z_\nu(t+1)=Jz_\nu(t)$. Both rules take the form
$z_\nu(t+1)=T_h(z_\nu(t))$, where
\[
 T_h\colon\R^2\longrightarrow\R^2,\qquad
 T_h(\alpha,\beta)=(\beta,-\alpha+h\pos{\beta}).
\]

Let $\mathcal Q_\nu(t)$ denote the quadrant of the column $z_\nu(t)$, with the usual numbering
I--IV. Define the normalized column by
\begin{equation}\label{normalcol}
 \widehat z_\nu(t)=\begin{cases}
 J^{-1}z_\nu(t),&\mathcal Q_\nu(t)=\mathrm{III},\\
 z_\nu(t),&\mathcal Q_\nu(t)\ne\mathrm{III}.
 \end{cases}
\end{equation}
We will use the two counts
\begin{equation}\label{counts}
\begin{aligned}
 r_\nu(t)&=\#\{0\le \ell<t:\ y_{a_\ell\nu}(\ell)<0\},\\
 m_\nu(t)&=\#\{0\le \ell<t:\ \mathcal Q_\nu(\ell)=\mathrm{III}\}.
\end{aligned}
\end{equation}
Thus $r_\nu(t)$ counts $H$-steps and $m_\nu(t)$ counts exits from quadrant III during the
first $t$ steps.
\end{defn}

\Needspace{8\baselineskip}
\begin{lem}[The action of a sequence of steps on a single column]\label{column}
Suppose that $x_{ij}>0$ and that none of the matrices $Y(t)$ obtained by alternating the
mutations $\mu_i,\mu_j$ has a zero off-diagonal entry. For any $\nu\notin\{i,j\}$ and any
integer $t\ge0$, the normalized column and counts of Definition~\ref{def:counts} satisfy
\begin{equation}\label{pow}
 \widehat z_\nu(t)=(-1)^{m_\nu(t)}H^{r_\nu(t)}\widehat z_\nu(0).
\end{equation}
\end{lem}
\begin{proof}
If $y_{a_t\nu}(t)<0$, the initial column of the step lies in quadrant I or II, and its image
has positive first coordinate. At both ends of the step the normalization~\Eq{normalcol}
leaves the column unchanged, so $\widehat z_\nu(t+1)=H\widehat z_\nu(t)$.
If $y_{a_t\nu}(t)>0$, the step is given by $J$ and there are exactly two possible transitions,
\[
 \mathrm{IV}\xrightarrow{J}\mathrm{III},
 \qquad \mathrm{III}\xrightarrow{J}\mathrm{II}.
\]
By~\Eq{normalcol}, the first transition acts on the normalized column as $J^{-1}J=I_2$, and
the second as $JJ=-I_2$. Thus in the first $t$ steps the factor $H$ occurs $r_\nu(t)$ times,
and the factor $-I_2$ occurs $m_\nu(t)$ times. This proves~\Eq{pow} regardless of whether the
$H$-steps occur at even or odd times.
\end{proof}

\Needspace{4\baselineskip}
\begin{lem}[Synchronization]\label{sync}
Let $X\in\A$, let $x_{ij}>0$, and suppose that all the matrices $Y(t)$ in
Definition~\ref{def:Y} have nonzero off-diagonal entries. For any $\nu,\nu'\notin\{i,j\}$ and
any integer $t\ge0$, the numbers of $H$-steps during the first $t$ mutations
(Definition~\ref{def:counts}) satisfy
\[
r_\nu(t)\ge\lfloor t/3\rfloor,\qquad |r_\nu(t)-r_{\nu'}(t)|\le4.
\]
\end{lem}
\begin{proof}
Each $J$-step leads from quadrant IV to III or from III to II by Definition~\ref{def:counts}.
Thus any three consecutive steps include an $H$-step. This gives the first bound. Let
$c_\nu(t)$ count the times $0\le\ell<t$ at which $\mathcal Q_\nu(\ell)=\mathrm{IV}$. By the
formula for $T_h$, every exit from quadrant IV leads to III, and III can be entered only from
IV. Thus for $t\ge0$ we have
\[
 m_\nu(t)-c_\nu(t)=
 \mathbf 1_{\{\mathcal Q_\nu(0)=\mathrm{III}\}}-
 \mathbf 1_{\{\mathcal Q_\nu(t)=\mathrm{III}\}},
 \qquad |m_\nu(t)-c_\nu(t)|\le1 .
\]
Here $\mathbf 1$ denotes the indicator of a condition. Indeed, $m_\nu(t)$ counts visits to
quadrant III at times $0$ through $t-1$, whereas $c_\nu(t)$ counts visits to the same quadrant
at times $1$ through $t$. Subtracting leaves only the two endpoint terms.

We compare $m_\nu(t)$ for different initial directions at the same value of $h$. The
positively homogeneous map $T_h$ induces an orientation-preserving homeomorphism of the circle
of directions. Both linear parts have determinant $1$, and the inverse map is
$(U,V)\mapsto(h\pos U-V,U)$. Represent each initial angle $\alpha_\nu$ by a number in
$[\pi,3\pi)$, where $\pi$ denotes the ratio of the circumference of a circle to its diameter.
Let $g:\R\to\R$ be the increasing lift of the angle map satisfying $g(\pi)=\pi/2$ and
$g(\alpha+2\pi)=g(\alpha)+2\pi$. Then $g(3\pi/2)=\pi$ and $g(3\pi)=5\pi/2$. To keep the angle
in the chosen interval, the value $g(\alpha)$ must be increased by $2\pi$ precisely on exiting
quadrant III. Denoting by $g^t$ the iterate of $g$ of order $t$, we obtain
\[
 m_\nu(t)=-\left\lfloor\frac{g^t(\alpha_\nu)-\pi}{2\pi}\right\rfloor .
\]
Since $|\alpha_\nu-\alpha_{\nu'}|<2\pi$, monotonicity and the translation rule for $2\pi$ give
$|g^t(\alpha_\nu)-g^t(\alpha_{\nu'})|<2\pi$. Hence $|m_\nu(t)-m_{\nu'}(t)|\le1$. Finally,
by~\Eq{counts},
\[
 r_\nu(t)=t-m_\nu(t)-c_\nu(t)=t-2m_\nu(t)+(m_\nu(t)-c_\nu(t)).
\]
Subtracting the two equalities for $\nu,\nu'$ gives the bound $2+1+1=4$.
\end{proof}
After interchanging the coordinates, the map $T_h$ belongs to the family studied by Lagarias
and Rains~\cite{LR}.

\Needspace{16\baselineskip}
\section{The ring associated with a pair of vertices}\label{sec:ret}
\begin{defn}[Column types]\label{def:pairtype}
Let $\Gamma$ be a complete orientation and $i\to j$ one of its arrows. Write $\gamma_{ij}$ for
the orientation of the edges incident to at least one of the vertices $i,j$. For a piece $S$
we write $\gamma_{ij}(S)$ when $\Gamma=\Gamma(S)$. Put $h=x_{ij}$. For each $\nu\notin\{i,j\}$
choose the matrix $M_\nu$ by the rule
\begin{equation}\label{Mpair}
 M_\nu=
 \begin{cases}
 M_-(h)=\left(\begin{smallmatrix}0&1\\-1&h\end{smallmatrix}\right),
       &i\to \nu\to j,\\[3pt]
 M_+(h)=\left(\begin{smallmatrix}h&1\\-1&0\end{smallmatrix}\right),
       &\text{otherwise}.
 \end{cases}
\end{equation}
We say that column $\nu$ has \emph{type $M_-$} or \emph{type $M_+$} according to this choice.
Its type is determined by $\Gamma$ and remains fixed when we substitute an arbitrary matrix
$X\in\A$. When no argument is displayed, $M_-$ and $M_+$ are evaluated at $h=x_{ij}$. For
every $h$ we have $\det M_+=\det M_-=1$.
\end{defn}

\begin{defn}[The pair substitution]\label{def:B}
Given an arrow $i\to j$ of a complete orientation $\Gamma$, the matrices $M_\nu$ of
Definition~\ref{def:pairtype}, and an integer $d\ge1$, define a map $B_d\colon\A\to\A$ as
follows. Write $w_\nu=(x_{i\nu},x_{j\nu})\tr$ for the column indexed by $\nu\notin\{i,j\}$.
For $X'=B_d(X)$, set
\[
 x'_{ij}=h,\qquad w'_\nu=(x'_{i\nu},x'_{j\nu})\tr=M_\nu^d w_\nu.
\]
Determine the remaining entries by requiring that $\Pi_{k\ell}=h x_{k\ell}-\det(w_k,w_\ell)$
from~\Eq{chart} be preserved. Explicitly, for $k,\ell\notin\{i,j\}$ with $k<\ell$, set
\begin{equation}\label{outside}
 x'_{k\ell}=x_{k\ell}+
       \frac{\det(w'_k,w'_\ell)-\det(w_k,w_\ell)}{h}.
\end{equation}
At $h=0$ we evaluate the fraction after canceling $h$, as justified below. Throughout, vectors
in a determinant are its columns. In all compositions we use the types determined by the
original orientation, even after leaving its orthant. When several pairs occur together, we
write $\Bpair{ij}$ for the substitution $B_1$ associated with the arrow $i\to j$.
\end{defn}

If $w'_\nu=A_\nu w_\nu$, the correction term in~\Eq{outside} is
\begin{equation}\label{add}
 \frac{\det(A_k w_k,A_\ell w_\ell)-\det(w_k,w_\ell)}{h}.
\end{equation}
Recall that the matrix $J$ in Definition~\ref{def:step} satisfies $\det J=1$. When
$A_\nu=M_\nu^d$, all the matrices $A_\nu$ have at $h=0$ the same value $J^d$. Thus the
numerator vanishes at $h=0$ and is divisible by $h$ in the polynomial ring. The same argument
applies to $M_\nu^{-d}$ since $\det M_\nu=1$ for every $h$. Hence $B_d$ is a polynomial
automorphism. Preservation of $h,\Pi_{k\ell}$ and the action on the columns give $B_d=B_1^d$.

\Needspace{13\baselineskip}
\begin{lem}[An identity for the original branch from two visits to one piece]\label{return}
Let $F$ be a piecewise polynomial invariant on an admissible partition $\mathcal S$, let
$S\in\mathcal S$, and suppose that $i\to j$ in $\Gamma(S)$. For the pair substitutions of
Definition~\ref{def:B} there is an integer $d>0$, the same for all $\nu\notin\{i,j\}$, such
that the identity below holds throughout $\A$.
\[
                         P_S\circ B_d=P_S .
\]
More precisely, take any $X\in\Int S$ satisfying the condition of Lemma~\ref{generic} and
consider the sequence $Y(t)$ of Definition~\ref{def:Y}. Let $S(t)$ be the piece whose interior
contains $Y(t)$, and let $A_t$ be the composition of the first $t$ polynomial substitutions
$M_{\Gamma(S(q)),a_q}$ applied in the order $q=0,\ldots,t-1$, with $A_0=\id$. Then there are
even times $t_1<t_2$ and an integer $d>0$ such that
\[
 S(t_1)=S(t_2),\qquad A_{t_2}=A_{t_1}\circ B_d,\qquad
 r_\nu(t_2)-r_\nu(t_1)=d\quad(\nu\notin\{i,j\}).
\]
The piece $S(t_1)$ need not be the initial piece $S$.
\end{lem}
\begin{proof}
For the chosen $X$, fix $\nu_0\notin\{i,j\}$. At each even time $t$ record the tuple
\[
 \left(S(t),\,\bigl(\mathcal Q_\nu(t),\,m_\nu(t)\bmod 2,\,r_\nu(t)-r_{\nu_0}(t)\bigr)_{\nu\notin\{i,j\}}\right).
\]
We seek even times $t_1<t_2$ at which the tuples agree and $r_\nu(t_2)>r_\nu(t_1)$ for every
$\nu$. There are only finitely many possible tuples. Indeed, the numbers of pieces and
quadrants are finite, and Lemma~\ref{sync} gives $|r_\nu(t)-r_{\nu_0}(t)|\le4$. Choose a tuple
that recurs infinitely often. Fix one time $t_1$ at which it occurs. By the same lemma,
$r_\nu(t)\ge\lfloor t/3\rfloor$, so any sufficiently late recurrence $t_2$ will do. Since the
differences $r_\nu-r_{\nu_0}$ agree at the two times, we obtain the same number for every
$\nu$,
\[
 d=r_\nu(t_2)-r_\nu(t_1)=r_{\nu_0}(t_2)-r_{\nu_0}(t_1)>0.
\]

Put $A=A_{t_1}$ and $A'=A_{t_2}$. By Lemma~\ref{transport} these are polynomial automorphisms.
Every intermediate image is in the interior of its piece. Consequently, in some neighborhood
of $X$ both compositions agree with the corresponding sequences of mutations. Both paths end
in the piece $S'=S(t_1)=S(t_2)$.

We claim that $A'=A\circ B_d$. By Lemma~\ref{column}, the matrix acting on the normalized
column over $t$ steps is $(-1)^{m_\nu(t)}H^{r_\nu(t)}$. At times $t_1$ and $t_2$ the signs
agree, as do the quadrants that determine how to undo the normalization~\Eq{normalcol}. Since
\[
 (-1)^{m_\nu(t_2)}H^{r_\nu(t_2)}
   =(-1)^{m_\nu(t_1)}H^{r_\nu(t_1)}H^d
\]
it suffices to apply $H^d$ to the \emph{initial} normalized column and then apply the
transformation for the first $t_1$ steps.

If $\Gamma(S)$ contains a path $i\to \nu\to j$, then the column $z_\nu(0)=Jw_\nu$ lies in
quadrant III and $\widehat z_\nu(0)=w_\nu$. Thus the action on $w_\nu$ is $H^d=M_-^d$. In all
other cases $\widehat z_\nu(0)=Jw_\nu$, and the action on $w_\nu$ is $J^{-1}H^dJ=M_+^d$. This
is the rule of Definition~\ref{def:B}. We are comparing polynomial formulas with the step
types already fixed, so there is no need to determine the quadrants again after applying
$B_d$. Both compositions have even length, so they preserve $h$ and, by Lemma~\ref{pf}, all
$\Pi_{k\ell}$. Formula~\Eq{reconstruct} recovers all remaining entries. We have proved
$A'=A\circ B_d$ on an open set, so it holds identically.

Now Lemma~\ref{transport} gives
\[
 P_S=P_{S'}\circ A'=P_{S'}\circ A\circ B_d=P_S\circ B_d .\qedhere
\]
\end{proof}

\begin{rem}[A common exponent]\label{rem:common}
For every piecewise polynomial invariant on an admissible partition there is an integer $d>0$
such that $P_S\circ B_d=P_S$ simultaneously for all pieces $S$ and all arrows $i\to j$ in
$\Gamma(S)$. In each case we construct $B_d$ for the pair in question and the orientation
$\Gamma(S)$ as in Definition~\ref{def:B}. It suffices to take a common multiple of the
finitely many exponents in Lemma~\ref{return} and use $B_{qd}=B_d^q$ for $q\ge1$.
\end{rem}

\begin{defn}[Eigenvector coordinates and pair rings]\label{def:rings}
Fix an arrow $i\to j$ of a complete orientation $\Gamma$ and put $h=x_{ij}$. Regard $h$ as an
indeterminate. Adjoin to $\R(h)$ a root $\lambda$ of $\lambda^2-h\lambda+1=0$ and denote the
resulting field by $K_{ij}$. For each $\nu\notin\{i,j\}$ take the type specified in
Definition~\ref{def:pairtype}. For $\rho=\lambda,\lambda^{-1}$ put
\[
 L_\nu(\rho)=
 \begin{cases}
 x_{i\nu}-\rho x_{j\nu},&M_\nu=M_-,\\
 \rho x_{i\nu}+x_{j\nu},&M_\nu=M_+ ,
 \end{cases}
 \qquad u_\nu=L_\nu(\lambda),\quad v_\nu=L_\nu(\lambda^{-1}).
\]
All indices $k,\ell,a,b$ in the next formula are distinct from $i,j$. In the polynomial ring
in the remaining coordinates over $K_{ij}$, define
\begin{equation}\label{pairring}
 \mathcal R_{ij}(\gamma_{ij})
 =A_n\cap K_{ij}\big[(\Pi_{k\ell})_{k<\ell},(u_av_b)_{a,b}\big].
\end{equation}
This ring is associated with an unordered pair. Even when the vertices are listed in reverse
order, the formulas for the substitution use the order given by the arrow. For a fixed orthant
we suppress $\gamma_{ij}$ and write $\mathcal R_{ij}$.
For any set $E$ of unordered pairs of vertices, put
\[
 L_E=\bigcap_{\{i,j\}\in E}\mathcal R_{ij},
 \qquad
 R_\Gamma=\bigcap_{\{i,j\}\subseteq\{1,\ldots,n\},\, i\ne j}\mathcal R_{ij}.
\]
Both intersections are taken in $A_n$ for a fixed $\Gamma$. When $E=\varnothing$, set $L_E=A_n$.
\end{defn}

\Needspace{14\baselineskip}
\begin{lem}[The pair ring and equality of degrees]\label{pair}
Let $i\to j$ be an arrow of a complete orientation $\Gamma$, and let $P\in A_n$. In the
notation of Definitions~\ref{def:B} and~\ref{def:rings}, the following conditions are
equivalent.
\begin{enumerate}\setlength{\itemsep}{0pt}
\item $P\circ B_d=P$ for some integer $d>0$.
\item $P\circ B_1=P$.
\item $P\in\mathcal R_{ij}(\gamma_{ij})$.
\item In the expansion of $P$ in monomials $u^\alpha v^\beta$ with coefficients in
$K_{ij}[(\Pi_{k\ell})_{k<\ell}]$, every monomial with nonzero coefficient has the same total
degree in $u$ as in $v$, that is, $\sum_\nu\alpha_\nu=\sum_\nu\beta_\nu$.
\end{enumerate}
In particular, every branch $P_S$ of a piecewise polynomial invariant belongs to $R_{\Gamma(S)}$.
\end{lem}
\begin{proof}
Over the field $K_{ij}$, we may replace all variables other than $h$ by the independent
coordinates $\Pi_{k\ell},x_{i\nu},x_{j\nu}$. Indeed, the inverse substitution is
\[
 x_{k\ell}=\frac{\Pi_{k\ell}+x_{ik}x_{j\ell}-x_{i\ell}x_{jk}}{h},
 \qquad h^{-1}\in K_{ij}.
\]
The change from each pair $x_{i\nu},x_{j\nu}$ to $u_\nu,v_\nu$ is also invertible, since
$\lambda\ne\lambda^{-1}$. This proves existence and uniqueness of the expansion in part~4.

From~\Eq{Mpair} and $\rho^2-h\rho+1=0$ it follows that
$L_\nu(\rho)\circ B_1=\rho L_\nu(\rho)$. We verify this for both column types. For type $M_-$
we obtain
\[
  x_{j\nu}-\rho(-x_{i\nu}+h x_{j\nu})
       =\rho(x_{i\nu}-\rho x_{j\nu}),
\]
and for type $M_+$ we have
\[
  \rho(hx_{i\nu}+x_{j\nu})-x_{i\nu}
       =\rho(\rho x_{i\nu}+x_{j\nu}).
\]
Thus, writing $|\alpha|=\sum_\nu\alpha_\nu$ and $|\beta|=\sum_\nu\beta_\nu$, we obtain
\[
 (u^\alpha v^\beta)\circ B_d
     =\lambda^{d(|\alpha|-|\beta|)}u^\alpha v^\beta .
\]
The substitution acts trivially on the coefficient ring $K_{ij}[(\Pi_{k\ell})_{k<\ell}]$.
Hence the displayed factor fully describes the action of $B_d$ on each term. Since
$h=\lambda+\lambda^{-1}$ is transcendental over $\R$, no positive power of $\lambda$ equals
one. Comparing coefficients proves the equivalence of parts~1 and~4.

When the degrees agree, we can pair all the $u$ factors with the $v$ factors to obtain a
product of generators $u_av_b$. Different pairings are related by the identities
$(u_av_b)(u_cv_e)=(u_av_e)(u_cv_b)$. Thus part~4 implies part~3. Conversely, every generator
in~\Eq{pairring} is fixed by $B_1$, so part~3 implies part~2. Finally, part~2 implies part~1
with $d=1$. The assertion about branches follows from Lemma~\ref{return}.
\end{proof}
Formula~\Eq{Mpair} uses only the directions of the edges incident to $i$ or $j$. Hence two
complete orientations that agree on these $2n-3$ edges determine the same pair ring
$\mathcal R_{ij}$.

\begin{cor}[The Pfaffian belongs to every pair ring]\label{pfpair}
If $n$ is even, then for every complete orientation $\Gamma$ and each of its arrows $i\to j$
we have $\pi\in\mathcal R_{ij}(\gamma_{ij})$. Consequently, $\pi\in R_\Gamma$.
\end{cor}
\begin{proof}
Fix an arrow $i\to j$ in $\Gamma$. By Lemma~\ref{pf} each mutation reverses the sign of the
Pfaffian, so any two consecutive mutations preserve it. This identity extends from an open
orthant to the entire polynomial substitution. To apply Lemma~\ref{return} to the prescribed
orientation, take the identically zero invariant and refine the one-piece partition of $\A$ as
in Lemma~\ref{refinement}. The resulting partition has a piece with interior $O_\Gamma$. For
this piece the second assertion of Lemma~\ref{return} gives $B_d=A_{t_1}^{-1}\circ A_{t_2}$,
where both compositions $A_{t_1},A_{t_2}$ have even length and preserve $\pi$. Thus
$\pi\circ B_d=\pi$. By Lemma~\ref{pair} we have $\pi\in\mathcal R_{ij}$ for each pair.
\end{proof}

\Needspace{15\baselineskip}
\begin{lem}[Real generators of the pair ring]\label{realpair}
Let $i\to j$ be an arrow of a complete orientation $\Gamma$ and set $h=x_{ij}$. For each
$\nu\notin\{i,j\}$, use its column type from Definition~\ref{def:pairtype} to define
$P_\nu,Q_\nu$ and $\varepsilon_\nu$ by the table
\[
\begin{array}{c|cc|c}
 M_\nu&P_\nu&Q_\nu&\varepsilon_\nu\\ \hline
 M_+&x_{i\nu}&x_{j\nu}&1\\
 M_-&-x_{j\nu}&x_{i\nu}&-1
\end{array}
\]
Then the eigenvector coordinates of Definition~\ref{def:rings} satisfy
$u_\nu=\lambda P_\nu+Q_\nu$ and $v_\nu=\lambda^{-1}P_\nu+Q_\nu$. The ring
$\mathcal R_{ij}(\gamma_{ij})$ is generated over $\R$ by the coordinate $h$ and the
polynomials
\begin{align*}
 S_{ab}&=u_av_b+u_bv_a
       =2(P_aP_b+Q_aQ_b)+h(P_aQ_b+Q_aP_b) &&(a\le b),\\
 D_{ab}&=\frac{u_av_b-u_bv_a}{\lambda-\lambda^{-1}}=P_aQ_b-Q_aP_b &&(a<b),\\
 Y_{ab}&=x_{ab}-\tfrac14(\varepsilon_a-\varepsilon_b)
                      (x_{ia}x_{ib}-x_{ja}x_{jb}) &&(a<b).
\end{align*}
Here $a,b\notin\{i,j\}$, and $h$ remains an indeterminate.
\end{lem}
\begin{proof}
The invariance of $S_{ab},D_{ab}$ follows from their expressions in terms of $u,v$ and
Lemma~\ref{pair}. The definition of $\Pi_{ab}$ gives
\[
 hY_{ab}=\Pi_{ab}+\tfrac12(1+\varepsilon_a\varepsilon_b)D_{ab}
                         -\tfrac14(\varepsilon_a-\varepsilon_b)S_{ab}.
\]
Hence $h(Y_{ab}\circ B_1-Y_{ab})=0$. Canceling the nonzero polynomial $h$ in $A_n$ proves the
invariance of $Y_{ab}$.

Pass to the coordinates $h,P_\nu,Q_\nu,Y_{ab}$. By the table we recover $x_{i\nu},x_{j\nu}$
from $P_\nu,Q_\nu$ by a signed permutation. We then have
\[
 x_{ab}=Y_{ab}+\tfrac14(\varepsilon_a-\varepsilon_b)
                       (x_{ia}x_{ib}-x_{ja}x_{jb}).
\]
The inverse substitution is therefore polynomial even at $h=0$. In these coordinates the same
matrix acts on all columns $(P_\nu,Q_\nu)\tr$, namely $M_+$.

Since all $Y_{ab}$ are fixed, comparing the coefficients of monomials in the $Y_{ab}$ shows
that each coefficient is invariant under the simultaneous action of $M_+$ on the columns
$W_a=(P_a,Q_a)\tr$. It suffices to express each coefficient in terms of $S_{ab},D_{ab}$ over
$\R[h]$. The substitution is linear in each column, so we can treat separately the components
that are homogeneous in each column.

\emph{Reduction to the multilinear case.} If the degree in $W_a$ is $d>0$, replace this column
by $t_1W_{a,1}+\cdots+t_dW_{a,d}$ and take the coefficient of $t_1\cdots t_d$ divided by $d!$.
The result is linear in each new column. It remains invariant because
\[
 M_+\left(\sum_{s=1}^d t_sW_{a,s}\right)=\sum_{s=1}^d t_s M_+W_{a,s}.
\]
Identifying the copies by setting $W_{a,1}=\cdots=W_{a,d}=W_a$ recovers the original
polynomial. Indeed, this multiplies it by the coefficient of $t_1\cdots t_d$ in
$(t_1+\cdots+t_d)^d/d!$, which is one.

Repeat the procedure for every column of positive degree. Renumber the resulting copies from
$1$ to $m$. Define the forms $S_{ab},D_{ab}$ on the copies by the same formulas as on the
original columns. Identifying the copies gives the corresponding forms on the original
columns, with $D_{aa}=0$ and $D_{ba}=-D_{ab}$. It thus suffices to prove the assertion for a
multilinear invariant $F(W_1,\ldots,W_m)$.

\emph{Reduction to a symmetric form.} We induct on the number $m$ of arguments. For $m=0$ we
have $F\in\R[h]$. For $m\ge1$ assume that the assertion holds for fewer arguments. If $a<b$,
let $F^{(ab)}$ be obtained from $F$ by interchanging the arguments $W_a,W_b$. The difference
$F-F^{(ab)}$ is alternating and bilinear in these two arguments. Write it as
\[
 A P_aP_b+B P_aQ_b+C Q_aP_b+D Q_aQ_b,
\]
where $A,B,C,D$ depend only on $h$ and the remaining columns. Skew-symmetry gives $A=D=0$ and
$C=-B$. Hence
\[
 F-F^{(ab)}=(P_aQ_b-Q_aP_b)B=D_{ab}B.
\]
The polynomial $B$ is multilinear in the remaining $m-2$ columns. Since the same matrix acts
on all columns, $F^{(ab)}$ is invariant whenever $F$ is. The determinant $D_{ab}$ is fixed
because $\det M_+=1$. Canceling $D_{ab}$ in the invariance identity for $D_{ab}B$ proves that
$B$ is invariant. By induction $B$, and hence $F-F^{(ab)}$, can be expressed in terms of the
stated generators.

For instance, if $F=u_1u_2v_3v_4+v_1v_2u_3u_4$, interchanging the second and third columns gives
\[
 \begin{aligned}
 F-F^{(23)}
 &=(u_1v_4-v_1u_4)(u_2v_3-v_2u_3)\\
 &=(\lambda-\lambda^{-1})^2D_{14}D_{23}
   =(h^2-4)D_{14}D_{23}.
 \end{aligned}
\]
Every permutation $\sigma$ is a product of transpositions. Summing the differences at
successive steps shows that $F-F^\sigma$ can also be expressed in terms of the generators.
Averaging these differences over all $m!$ permutations $\sigma$ gives the required
representation of
\[
 F-\frac1{m!}\sum_{\sigma} F^\sigma .
\]
It remains to prove the assertion for the second term, a symmetric multilinear invariant. This
includes the case $m=1$.

\emph{The symmetric form.} Suppose now that $F$ is symmetric. It is uniquely determined by the
polynomial $f(W)=F(W,\ldots,W)$. Indeed, by multilinearity and symmetry, $F(W_1,\ldots,W_m)$
equals the coefficient of $t_1\cdots t_m$ in
\[
 \frac1{m!}f(t_1W_1+\cdots+t_mW_m).
\]
The polynomial $f$ is homogeneous of degree $m$ in $W=(P,Q)\tr$ and is fixed by $M_+$. By
part~4 of Lemma~\ref{pair} applied to a single column, for odd $m$ we have $f=0$, and for
$m=2k$ the only possibility is
\[
 f(W)=c(h)\,q(W)^k,\qquad
 q(W)=(\lambda P+Q)(\lambda^{-1}P+Q)=P^2+hPQ+Q^2.
\]
The coefficient $c(h)$ belongs to $\R[h]$ because it is the coefficient of $P^{2k}$ in $f$.
Finally,
\[
 q\left(\sum_{a=1}^m t_aW_a\right)
 =\sum_{a=1}^m t_a^2q(W_a)+\sum_{a<b}t_at_bS_{ab}.
\]
To obtain $t_1\cdots t_{2k}$ in the $k$th power of the right-hand side, we must select a term
$t_at_bS_{ab}$ from each factor, using each index exactly once. Thus the desired coefficient
is a sum of products of $k$ forms $S_{ab}$. The polarization formula now gives the required
representation of $F$ over $\R[h]$. This completes the induction.
\end{proof}

\Needspace{9\baselineskip}
\section{Pair substitutions and the lowest-degree homogeneous part}\label{sec:rot}
\begin{defn}[The family $\Phi_{ij}(\tau)$]\label{def:family}
Let $i\to j$ be an arrow of a complete orientation $\Gamma$. Set $h=x_{ij}$ and choose $M_\nu$
as in Definition~\ref{def:pairtype}. For an independent parameter $\tau$ define a rational
substitution $\Phi_{ij}(\tau)\colon\A\dashrightarrow\A$. Set $x^\prime_{ij}=h$ and, for
$\nu\notin\{i,j\}$, put
\begin{equation}\label{cayley}
 \binom{x_{i\nu}}{x_{j\nu}}\longmapsto C_\nu(\tau,h)\binom{x_{i\nu}}{x_{j\nu}},
 \qquad C_\nu(\tau,h)=(I_2+\tau M_\nu)(I_2+\tau M_\nu^{-1})^{-1}.
\end{equation}
In both cases the denominator is $1+h\tau+\tau^2$. The numerators are given explicitly by
\[
 (1+h\tau+\tau^2)\,C_\nu(\tau,h)=
 \begin{cases}
 \begin{pmatrix}
 1-\tau^2+h(2\tau+h\tau^2)&2\tau+h\tau^2\\
 -2\tau-h\tau^2&1-\tau^2
 \end{pmatrix},&M_\nu=M_+,\\[8pt]
 \begin{pmatrix}
 1-\tau^2&2\tau+h\tau^2\\
 -2\tau-h\tau^2&1-\tau^2+h(2\tau+h\tau^2)
 \end{pmatrix},&M_\nu=M_- .
 \end{cases}
\]
For $\{k,\ell\}\cap\{i,j\}=\varnothing$, add to $x_{k\ell}$ the expression~\Eq{add} with
$A_\nu=C_\nu(\tau,h)$. By~\Eq{outside} this preserves $\Pi_{k\ell}$.
\end{defn}

\Needspace{7\baselineskip}
\begin{lem}[A family of substitutions for a single pair]\label{family}
Let $i\to j$ be any arrow of a complete orientation $\Gamma$ and let $P\in A_n$. For the
substitution of Definition~\ref{def:family} and the ring of Definition~\ref{def:rings} we have
\[
 P\circ\Phi_{ij}(\tau)=P \quad\Longleftrightarrow\quad
 P\in\mathcal R_{ij}(\gamma_{ij}).
\]
The left-hand side is an identity of rational functions in the independent parameter $\tau$
and the entries of $X$. Moreover, $\det C_\nu(\tau,h)=1$ for every $\nu\notin\{i,j\}$.
\end{lem}
\begin{proof}
The linear form $u_\nu$ is multiplied by $\eta=(1+\tau \lambda)/(1+\tau \lambda^{-1})$, and
$v_\nu$ by $\eta^{-1}$. In particular, $\det C_\nu=1$. Since $\eta$ is nonconstant in $\tau$,
the monomials $u^\alpha v^\beta$ that are fixed are precisely those satisfying
$|\alpha|=|\beta|$. By part~4 of Lemma~\ref{pair}, this condition characterizes membership in
the pair ring.
\end{proof}

\begin{defn}[Coordinate planes and the action on matrices]\label{def:plane}
For distinct $i,j$ and a two-by-two matrix $A$, write $g_{ij}(A)$ for the matrix that acts by
$A$ in the basis $(e_i,e_j)$ of the plane $\operatorname{span}(e_i,e_j)$ and fixes the other
basis vectors. If $A\in\SO(2)$, then $g=g_{ij}(A)$ belongs to the special orthogonal group
$\SO(n)=\{g:g^{\mathsf T}g=I_n,\ \det g=1\}$.
Its action on $\A$ is given by $X\mapsto gXg^{\mathsf T}$.
For a nonzero polynomial $P\in A_n$, denote by $P_d$ its lowest-degree nonzero homogeneous
part, using the total degree in all $x_{ab}$.
\end{defn}

\begin{lem}[Rotations from pair rings]\label{lowest}
Let $\Gamma$ be a complete orientation on $n$ vertices. Choose a set $E$ of pairs such that
the graph on $1,\ldots,n$ with edge set $E$ is connected. Let $P$ be a nonzero polynomial in
$L_E$ (Definition~\ref{def:rings}), and let $P_d$ be its lowest-degree nonzero homogeneous
part. Then
\[
 P_d(gXg^{\mathsf T})=P_d(X)\qquad(g\in\SO(n),\ X\in\A).
\]
\end{lem}
\begin{proof}
Fix the arrow $i\to j$ of one of the pairs and a real number $\tau$. At $h=0$ both matrices
in~\Eq{Mpair} equal $J$, and the denominator in~\Eq{cayley} is $1+\tau^2\ne0$. Thus all the
matrices $C_\nu(\tau,h)$ are regular at $h=0$ and have the common value
\[
 C_0(\tau)=(I_2+\tau J)(I_2-\tau J)^{-1}
 =\frac{1}{1+\tau^2}\begin{pmatrix}1-\tau^2&2\tau\\-2\tau&1-\tau^2\end{pmatrix}.
\]
Put $g=g_{ij}(C_0(\tau))\in\SO(n)$. We claim that, as $\varepsilon\to0$,
\begin{equation}\label{linear}
 \Phi_{ij}(\tau)(\varepsilon X)=\varepsilon\,gXg\tr+O(\varepsilon^2).
\end{equation}
First consider the change in $x_{k\ell}$ for $k,\ell\notin\{i,j\}$. In this paragraph
abbreviate $C_\nu(\tau,h)$ to $C_\nu$. By Lemma~\ref{family} we have $\det C_\ell=1$, so the
numerator of the correction term in~\Eq{add} is
\[
 \det(C_k w_k,C_\ell w_\ell)-\det(w_k,w_\ell)
 =\det\big((C_k-C_\ell)w_k,C_\ell w_\ell\big).
\]
For columns of the same type, $C_k-C_\ell$ vanishes identically. For different types,
by~\Eq{cayley} this difference equals, up to sign,
\[
 h\,\frac{2\tau+h\tau^2}{1+h\tau+\tau^2}
 \begin{pmatrix}1&0\\0&-1\end{pmatrix}.
\]
Dividing by $h$ gives a bilinear form in $w_k,w_\ell$ with coefficients regular at $h=0$. Upon
replacing $X$ by $\varepsilon X$, the correction is $O(\varepsilon^2)$ for columns of
different types and is identically zero for columns of the same type.

For the remaining coordinates use $C_\nu(\tau,\varepsilon h)=C_0(\tau)+O(\varepsilon)$. The
input column is $\varepsilon w_\nu$, so its image is
$\varepsilon C_0(\tau)w_\nu+O(\varepsilon^2)$. The coordinate $\varepsilon h$ is fixed. Direct
multiplication shows that in $gXg\tr$ the submatrix on $i,j$ is
$C_0(\tau)\,hJ\,C_0(\tau)\tr=hJ$, the columns $w_\nu$ are multiplied by $C_0(\tau)$, and the
entries $x_{k\ell}$ with $k,\ell\notin\{i,j\}$ are unchanged. This proves~\Eq{linear}. Thus
the rotation describes the differential of $\Phi_{ij}(\tau)$ at the origin. The substitution
itself depends on $h$ through~\Eq{cayley}.

Write $P(\varepsilon X)=\varepsilon^d P_d(X)+O(\varepsilon^{d+1})$. Substituting~\Eq{linear}
into the identity of Lemma~\ref{family} and comparing coefficients of $\varepsilon^d$ gives
$P_d(gXg^{\mathsf T})=P_d(X)$. As $\tau$ ranges over the reals, the matrices $C_0(\tau)$ run
through all rotations of the plane except $-I_2$, which is obtained in the limit
$\tau\to\infty$.

It remains to use connectivity. A quarter-turn along an edge of the graph interchanges the
coordinate axes at its endpoints up to signs. Edge transpositions of a connected graph
generate all permutations of its vertices. Indeed, along a path we can move one endpoint to
the other by successive transpositions and then restore the intermediate vertices to their
original positions. Thus conjugating edge rotations gives all rotations in every coordinate
plane. These generate $\SO(n)$. By left multiplication by such rotations we can reduce the
first column of an orthogonal matrix to $e_1$, then the second to $e_2$, and so on. The
determinant condition forces the last diagonal entry to be $1$.
\end{proof}

Bondal proved a related result for Poisson invariants~\cite[Section~5.3, p.~56 of the Russian
original, p.~692 of the English translation]{Bo}. The linear part of his bracket is the
Lie--Poisson bracket on the dual of the Lie algebra of skew-symmetric matrices, and the
lowest-degree parts of the Casimir generators are the standard invariants of the coadjoint
representation. The hypothesis of Lemma~\ref{lowest} is that $P$ belongs to the pair rings
associated with an arbitrary connected set of edges. The proof above derives the rotation
invariance from this hypothesis.

\begin{defn}[Normal form and restriction to it]\label{def:normal}
Put $m=\lfloor n/2\rfloor$. Let $\xi_1,\ldots,\xi_m$ be independent real parameters and
$\xi=(\xi_1,\ldots,\xi_m)$. Define the skew-symmetric matrix $Z(\xi)$ by specifying its only
potentially nonzero entries,
\[
 Z(\xi)_{2a-1,2a}=\xi_a,\qquad Z(\xi)_{2a,2a-1}=-\xi_a
 \quad(1\le a\le m).
\]
All other entries are zero. Rows and columns $2a-1,2a$ carry the submatrix $\xi_a J$, which we
call block number $a$. For odd $n$, the last row and column are zero. By the restriction of
$P$ to the normal form we mean the polynomial $P(Z(\xi))\in\R[\xi_1,\ldots,\xi_m]$ obtained by
this substitution. We may also choose in advance any $m$ disjoint ordered pairs of axes and
place the same blocks on them.
\end{defn}

\begin{cor}[Injectivity of restriction]\label{inject}
Let $\Gamma$ be a complete orientation, and suppose that the graph on all $n$ vertices with
edge set $E$ is connected. For the intersection $L_E$ of Definition~\ref{def:rings} and any
fixed placement of the blocks of $Z(\xi)$ from Definition~\ref{def:normal}, the following
assertions hold.
\begin{enumerate}\setlength{\itemsep}{1pt}
\item For every nonzero $P\in L_E$ with lowest-degree nonzero homogeneous part $P_d$, the
polynomial $P_d(Z(\xi))$ is nonzero and symmetric in $\xi_1,\ldots,\xi_m$. It is the
lowest-degree nonzero homogeneous part of $P(Z(\xi))$.
\item If $P,Q\in L_E$ and $P(Z(\xi))=Q(Z(\xi))$ for all $\xi\in\R^m$, then $P=Q$ on all of $\A$.
\end{enumerate}
\end{cor}
\begin{proof}
By the real normal form theorem for skew-symmetric matrices, every $X$ can be written as
$gZ(\xi)g^{\mathsf T}$ with $g$ orthogonal. We can arrange that $\det g=1$. If $\det g=-1$,
reflect one axis in a block and change the sign of the corresponding parameter. Thus if
$P_d(Z(\xi))$ were the zero polynomial, Lemma~\ref{lowest} would give $P_d(X)=0$ for every
$X$, contrary to the choice of $d$. Interchanging two blocks simultaneously interchanges two
pairs of axes and has determinant $+1$. This proves the symmetry of $P_d(Z(\xi))$. The
argument works for any placement of the blocks.

The substitution $Z(\xi)$ is linear in $\xi$, so the nonzero part $P_d(Z(\xi))$ of degree $d$
cannot cancel against the restrictions of higher-degree terms. Thus $P(Z(\xi))$ is nonzero for
every nonzero $P\in L_E$. Applying this to the difference of two polynomials proves
injectivity.
\end{proof}

\section{Vortex-free orthants and adjacent pairs}\label{sec:comp}
Definition~\ref{def:order} introduces proper cyclic orders. We use results of Fomin and
Neville~\cite[Propositions 4.4, 13.5, 13.11 and Theorem 7.1]{FN}. For complete orientations we
give a proof in the form needed here.

\Needspace{4\baselineskip}
\begin{lem}[Proper cyclic orders on complete graphs]\label{order}
A complete orientation admits a proper cyclic order if and only if it is vortex-free. When the
order exists, it is unique.
\end{lem}
\begin{proof}
Each triple uniquely determines its cyclic order. A transitive triple has a unique directed
path of length two, and in a cyclic triple all three paths give the same order. This settles
the case $n=3$. On four vertices with a common source $o$ and a triangle $a\to b\to c\to a$,
starting the order at $o$ would force $a<b<c<a$. For a common sink, reverse all arrows and the
cyclic order.

Every vortex-free quadruple admits a proper order. If it has no directed triangle, take the
transitive order. Otherwise the fourth vertex has both an in-neighbor and an out-neighbor in
the triangle. Up to relabeling and reversal of all arrows, we obtain the order $1<2<3<4$ with
every arrow pointing forward except $4\to1$. Indeed, we can cycle the vertices of the triangle
to single out the unique neighbor of the fourth vertex whose arrow has the opposite direction
from the other two. Checking all four triples verifies that $(1,2,3,4)$ is proper.

We now construct an order on the full vertex set. Fix a vertex $o$. For any two other vertices
$i,j$, write $i<j$ if the unique proper order on their triple is $(o,i,j)$. Exactly one of
$i<j$ and $j<i$ holds.

To check transitivity, suppose that $i<j$ and $j<k$. Cut the proper order of the quadruple
$\{o,i,j,k\}$ at $o$. The restrictions to $\{o,i,j\}$ and $\{o,j,k\}$ force the list
$(o,i,j,k)$. Restricting to $\{o,i,k\}$ gives $i<k$.

Place all the other vertices after $o$ in this linear order and close the list into a circle.
The order is proper on triples containing $o$ by construction. For $i<j<k$ it agrees with the
restriction of the order on the quadruple just considered. Uniqueness follows because every
comparison $i<j$ was forced.
\end{proof}

\subsection{Cuts and a matrix formula for \texorpdfstring{$U$}{U}}\label{sec:cut}
In the matrix $U_{\vv}(X)$ of Definition~\ref{def:U}, row and column indices are the vertex
labels. Changing the list $\vv$ leaves these labels unchanged. For any list we have
\[
                       X=\matU(X)\tr-\matU(X).
\]

\begin{lem}[Moving the first vertex to the end of the list]\label{cut}
Let $\vv=(v_1,\ldots,v_n)$ be any list of all vertices without repetition, let
$\vv'=(v_2,\ldots,v_n,v_1)$, and let $X\in\A$. Then the matrices of Definition~\ref{def:U}
satisfy
\[
 U_{\vv'}(X)=
 \bigl(I_n-Xe_{v_1}e_{v_1}\tr\bigr)\matU(X)
 \bigl(I_n-Xe_{v_1}e_{v_1}\tr\bigr)\tr .
\]
Consequently,
\[
 \det\bigl(U_{\vv'}(X)+tU_{\vv'}(X)\tr\bigr)
 =\det\bigl(\matU(X)+t\matU(X)\tr\bigr).
\]
In particular, for any vortex-free complete orientation $\Gamma$, the polynomial
$\chi_\Gamma(t,X)$ and all its coefficients are independent of the cut of the proper cyclic
order.
\end{lem}
\begin{proof}
\emph{Change of matrix.} Put $U=\matU(X)$ and $r=Xe_{v_1}$. Since $v_1$ comes first,
$Ue_{v_1}=e_{v_1}$. From $X=U\tr-U$ we obtain $U\tr e_{v_1}=e_{v_1}+r$, with $e_{v_1}\tr r=0$
(because $X$ has zero diagonal). Moving $v_1$ to the end of the list changes, for every
$b\ne v_1$, the entry $u_{v_1,b}$ of $U$ from $r_b$ to $0$ and the entry $u_{b,v_1}$ from $0$
to $-r_b$. All other entries stay fixed. Hence
\[
 U_{\vv'}(X)=U-e_{v_1}r\tr-r e_{v_1}\tr
   =(I_n-r e_{v_1}\tr)\,U\,(I_n-r e_{v_1}\tr)\tr .
\]
The last equality follows from the formulas above for $Ue_{v_1}$ and $U\tr e_{v_1}$.

\Needspace{6\baselineskip}
\emph{Preservation of the determinant.} The transposes are related by the same congruence.
Thus passing from $\vv$ to $\vv'$ multiplies the determinant of $U+tU\tr$ by
\[
 \det(I_n-r e_{v_1}\tr)^2=(1-e_{v_1}\tr r)^2=1
\]
(the first equality follows by expanding along row $v_1$). Repeating this move gives all cuts.
\end{proof}

\Needspace{14\baselineskip}
\begin{defn}[Projections and the matrix $F_Q$]\label{def:FQ}
Suppose that $X$ has no zero off-diagonal entries. In accordance with
Definition~\ref{def:arrows}, for a fixed vertex $k$ set
\[
 I=\{i:i\to k\}=\{i:x_{ik}>0\},\qquad
 O=\{o:k\to o\}=\{o:x_{ko}>0\}.
\]
These are the sets of in-neighbors and out-neighbors of $k$, respectively. Let $Q$ be the
diagonal projection onto the coordinates indexed by $O$ and $P=I_n-Q$ the projection onto
those indexed by $I\cup\{k\}$. For a column $v$, let $\Diag(v)$ denote the diagonal matrix
with diagonal $v$. In the notation of Definition~\ref{def:E},
\begin{equation}\label{projectors}
 Q=\Diag\bigl(\pos{-Xe_k}\bigr)\,\Diag\bigl(|Xe_k|+e_k\bigr)^{-1},
 \qquad P=I_n-Q.
\end{equation}
Indeed, for $i\ne k$ the diagonal entry is $\pos{-x_{ik}}/|x_{ik}|$, and for $i=k$ it is
$0/1$. For \emph{fixed} $P,Q$ define the map $F_Q\colon\A\to\R^{n\times n}$ by
\begin{equation}\label{FQ}
 \boxed{\displaystyle F_Q(Y)=I_n-P\pos{Y}P-Q\pos{Y}Q-PYQ.}
\end{equation}
\end{defn}

\begin{lem}[A matrix formula for passing from $X$ to $U$]\label{Uformula}
Suppose that $X\in\A$ has no zero off-diagonal entries and that its orientation $\Gamma$ is
vortex-free. Fix any vertex $k$. Let $I,O$ be the sets of in-neighbors and out-neighbors of
$k$, and let $Q$ be the projection onto the coordinates indexed by $O$, as in
Definition~\ref{def:FQ}. Within each of $I$ and $O$ we can list the vertices so that every
arrow points from an earlier vertex to a later one. With these lists, $\vv=(I,k,O)$ is a cut
of the proper order of $\Gamma$ and
\[
                           \matU(X)=F_Q(X).
\]
If $X'=\mu_k(X)$ also defines a vortex-free complete orientation, then $\vv'=(k,I,O)$ is a cut
of its proper order and
\[
                           U_{\vv'}(X')=F_Q(X')
\]
with the same projection $Q$ computed from $X$.
\end{lem}
\begin{proof}
By Lemma~\ref{order} the proper order exists. Start the list at $k$. The path $i\to k\to o$
forces every $o\in O$ to precede every $i\in I$. For an arrow $o_1\to o_2$ within $O$, the
path $k\to o_1\to o_2$ determines the order of its endpoints. For $i_1\to i_2$ within $I$ use
the path $i_1\to i_2\to k$. This gives the list $(k,O,I)$. A cyclic shift yields $(I,k,O)$.

In this cut every vertex of $I\cup\{k\}$ precedes every vertex of $O$. Within each group the
arrows point forward, including all arrows from $I$ to $k$. Hence the entries above the
diagonal of $\matU(X)$ in the first group are given by $-P\pos{X}P$, and in the second by
$-Q\pos{X}Q$. For a row in the first group and a column in the second, we need $-x_{ij}$
regardless of the sign of $x_{ij}$. This is exactly the contribution of $-PXQ$,
proving~\Eq{FQ}.

After mutation the out-neighbors of $k$ are the vertices of $I$ and the in-neighbors are those
of $O$. By the same argument the list starting at $k$ is $(k,I,O)$. The arrows within $I$ and
within $O$ are preserved by~\Eq{mutation}. Now $k$ precedes the vertices of $I$, and the
arrows from $k$ to $I$ again point forward. The dividing line between the groups $I\cup\{k\}$
and $O$ is unchanged. Hence formula~\Eq{FQ} with the same $P,Q$ gives $U_{\vv'}(X')$. This
also covers $I=\varnothing$ or $O=\varnothing$.
\end{proof}

\begin{rem}[Where the vortex-free hypothesis is needed]\label{rem:vortex}
For any $X\in\A$ with no zero off-diagonal entries and any vertex $k$, the matrix $F_Q$ of
Definition~\ref{def:FQ} satisfies identity~\Eq{UFcong} of Lemma~\ref{Fcong} even if the
orientation of $X$ contains a vortex. However, it may be impossible to identify $F_Q(X)$ with
$U_{\vv}(X)$ as in Lemma~\ref{Uformula} for any list $\vv$. Indeed, if $k$ is a common source
for a directed triangle, all three vertices of the triangle lie in $O$. On those vertices the
three nonzero off-diagonal entries of $F_Q(X)$ form a directed cycle. No simultaneous
permutation of rows and columns makes this submatrix upper triangular.
\end{rem}

\Needspace{17\baselineskip}
\begin{lem}[A single congruence for two matrices]\label{Fcong}
Suppose that $X\in\A$ has no zero off-diagonal entries. For any vertex $k$ set $X'=\mu_k(X)$
and $E=E_k(X)$ (Definition~\ref{def:E}), and compute $Q$ and $P$ from~\Eq{projectors} for $X$.
Using the same $Q$ and $P$ for both matrices, we have
\begin{equation}\label{UFcong}
                    F_Q(X')=E F_Q(X)E\tr .
\end{equation}
\end{lem}
\begin{proof}
Use the columns $a_k,b_k$ of Definition~\ref{def:E}. Since $Pe_k=e_k$, $Pa_k=a_k$, $Qb_k=b_k$,
and $PQ=0$, formula~\Eq{FQ} gives, for $V=F_Q(X)$,
\[
 Ve_k=e_k-a_k,\qquad e_k\tr V=e_k\tr-b_k\tr .
\]
Thus $EVe_k=-e_k$. Expanding the product gives
\begin{equation}\label{expand-E}
 \begin{aligned}
 EVE\tr&=EV-e_k(a_k-2e_k)\tr\\
       &=V+(a_k-2e_k)(e_k-b_k)\tr-e_k(a_k-2e_k)\tr\\
       &=V+a_ke_k\tr-e_ka_k\tr-(a_k-2e_k)b_k\tr .
 \end{aligned}
\end{equation}
On the other hand, Lemma~\ref{matmut} gives $X'=EXE\tr$. Within the group $I\cup\{k\}$ only
the signs of the edges incident to $k$ change. Within $O$ every entry is preserved. Finally,
$E\tr Q=Q$ and $e_k\tr XQ=b_k\tr$. Hence
\[
 \begin{aligned}
 P\pos{X'}P&=P\pos{X}P-a_ke_k\tr+e_ka_k\tr,\\
 Q\pos{X'}Q&=Q\pos{X}Q,\\
 PX'Q&=PXQ+(a_k-2e_k)b_k\tr .
 \end{aligned}
\]
Substitution into~\Eq{FQ} gives the right-hand side of~\Eq{expand-E}.
\end{proof}

\begin{lem}[Preservation of the generators under mutation]\label{pencil}
Let $\Gamma,\Gamma'$ be vortex-free complete orientations, and let $k$ be a vertex for which
there exists at least one matrix $X\in O_\Gamma$ with $\mu_k(X)\in O_{\Gamma'}$. Then, for
every $0\le r\le n$, the following equality is a polynomial identity on $\A$.
\[
                    c_{r,\Gamma}=c_{r,\Gamma'}\circ M_{\Gamma,k}.
\]
\end{lem}
\begin{proof}
For $X$ in the nonempty open set $O_\Gamma\cap\mu_k^{-1}(O_{\Gamma'})$, put $X'=\mu_k(X)$ and
$E=E_k(X)$. By Lemma~\ref{cut} we may choose the cuts of Lemma~\ref{Uformula}. Then
$U=\matU(X)=F_Q(X)$ and $U'=U_{\vv'}(X')=F_Q(X')$. Applying Lemmas~\ref{Fcong}
and~\ref{matmut} yields
\[
 \begin{aligned}
 \chi_{\Gamma'}(t,X')&=\det(U'+t(U')\tr)
   =\det\bigl(E(U+tU\tr)E\tr\bigr)\\
   &=(\det E)^2\det(U+tU\tr)=\chi_\Gamma(t,X).
 \end{aligned}
\]
On this nonempty open set we have $X'=M_{\Gamma,k}(X)$. Equality of the coefficients extends
to all of $\A$ as a polynomial identity.
\end{proof}

\subsection{Invariance of the generators and the pair rings}

\begin{lem}[Column types and arcs]\label{arc}
Let $\Gamma$ be a complete orientation with a proper cyclic order, let $i\to j$ be one of its
arrows, and let $\nu\notin\{i,j\}$. Then column $\nu$ has type $M_-$ in the sense of
Definition~\ref{def:pairtype} if and only if, on going around the circle in this order from
$i$ to $j$, we encounter $\nu$. In particular, if $i,j$ are adjacent in the cyclic order, all
columns of this pair have the same type.
\end{lem}
\begin{proof}
The path $i\to \nu\to j$ forces the order $(i,\nu,j)$. In all other cases the triple contains
one of the paths $\nu\to i\to j$, $i\to j\to \nu$, $j\to \nu\to i$. Each gives the order
$(i,j,\nu)$. For adjacent vertices the open arc from the tail to the head of the arrow is
either empty or contains all the other vertices.
\end{proof}

\Needspace{9\baselineskip}
\begin{lem}[Invariance of the generators for every pair]\label{allpairs}
Let $\Gamma$ be a vortex-free complete orientation. For each arrow $i\to j$ and every matrix
$X\in\A$ we have
\[
  \chi_\Gamma(t,\Bpair{ij}(X))=\chi_\Gamma(t,X),
\]
where $\chi_\Gamma$ and $\Bpair{ij}$ are given by Definitions~\ref{def:U} and~\ref{def:B} for
the same $\Gamma$. Consequently, $c_{r,\Gamma}\in R_\Gamma$ for all $0\le r\le n$.
\end{lem}
\begin{proof}
Take any matrix $X\in O_\Gamma$ and fix an arrow $i\to j$. Put $h=x_{ij}$. By Lemma~\ref{cut}
we may choose the cut $\vv=(i,L,j,R)$, where $L$ and $R$ list the vertices of the two open
arcs. From $X$ construct the matrix $U=\matU(X)$ of Definition~\ref{def:U}. Let $\beta$ be the
bilinear form given by $\beta(e_a,e_b)=U_{ab}$ in the standard basis. Then
$\beta(e_b,e_a)-\beta(e_a,e_b)=x_{ab}$, since $U\tr-U=X$.

We make three changes of basis. Our aim is to obtain a matrix of $\beta$ that is upper
triangular with unit diagonal in the order $\vv$ and whose transpose minus the matrix itself
is $B_1(X)$.

\emph{Step one.} For $\nu\in L$ put $f_\nu=e_\nu-x_{j\nu}e_j$ and move $e_j$ immediately after
$e_i$, giving the order $(i,j,L,R)$. Since $\beta(e_\nu,e_j)=x_{j\nu}$ and
$\beta(e_j,e_\nu)=0$, we have $\beta(f_\nu,e_j)=0$ and $\beta(f_\nu,f_\nu)=1$. For
$\nu,\ell\in L$, substitution into $\beta$ gives $\beta(f_\nu,f_\ell)=\beta(e_\nu,e_\ell)$,
and all other zeros below the diagonal are preserved. Thus the matrix is again upper
triangular with unit diagonal. On the column $(x_{i\nu},x_{j\nu})^{\mathsf T}$ this operation
acts by the matrix
\[
 T=\begin{pmatrix}1&-h\\0&1\end{pmatrix}\quad(\nu\in L)
\]
and it acts as the identity for $\nu\in R$. The operation is invertible. Its inverse adds to
$f_\nu$ the vector $x_{j\nu}e_j$, using the current value of $x_{j\nu}$, which the operation
itself preserves.

\emph{Step two.} In the block of two adjacent vertices, replace $(e_i,e_j)^{\mathsf T}$ by
$M_+(e_i,e_j)^{\mathsf T}$. The submatrix of $\beta$ on this pair is $T$, and direct
multiplication gives $M_+TM_+^{\mathsf T}=T$. Triangularity is preserved because all other
vertices follow the pair. Each column now undergoes the transformation $M_+$.

\emph{Step three.} Apply the inverse of step one using the current coordinates and restore the
order $\vv$. The combined action on a column indexed by $L$ is $T^{-1}M_+T=M_-$, and on a
column indexed by $R$ it is $M_+$. By Lemma~\ref{arc} this is precisely~\Eq{Mpair}.

On each quadruple $(i,j,k,\ell)$, adding multiples of $e_j$ to the basis vectors indexed by
$k,\ell$ preserves the Pfaffian of the skew-symmetric form in the order $(i,j,k,\ell)$. The
change of basis in the pair $e_i,e_j$ also preserves it, since $\det M_+=1$. Since $h$ is also
preserved, formula~\Eq{outside} identifies the skew-symmetrization of the resulting matrix
with $B_1(X)$. Triangularity and the unit diagonal now imply that the matrix of $\beta$ itself
is $\matU(B_1(X))$. All three changes of basis have determinant $\pm1$. Hence
$\chi_\Gamma(t,B_1(X))=\chi_\Gamma(t,X)$. This identity extends from $O_\Gamma$ to all of
$\A$. By Lemma~\ref{pair} each coefficient belongs to $\mathcal R_{ij}(\gamma_{ij})$. This
holds for every pair.
\end{proof}

\begin{rem}[Detecting a cyclic order that is not proper]\label{rem:wrongorder}
Let $\Gamma$ be any complete orientation and $\vv$ a cut of a cyclic order that is not proper
for $\Gamma$. Then for at least one arrow $i\to j$ of $\Gamma$ the coefficient of $t$ in
\[
 \det\bigl(U_{\vv}(X)+tU_{\vv}(X)\tr\bigr)
\]
does not belong to $\mathcal R_{ij}$. Here $U_{\vv}$ is determined by the list $\vv$, and the
ring by the arrows of $\Gamma$.

Indeed, choose a path of length two that violates the order. Label its endpoints $i,j$ in the
direction of the arrow joining them, and its middle vertex $\nu$. For this triple the column
type prescribed by~\Eq{Mpair} is opposite to the one prescribed by the arc. By Lemma~\ref{cut}
we may start the list at $i$. Set all coordinates to zero except $h=x_{ij}$, $x_{i\nu}$, and
$x_{j\nu}$. This subspace is preserved by $\Bpair{ij}$ because at most one column can be
nonzero. Expanding the determinant, we find that the coefficient of $t$ is
\[
 \begin{cases}
 n-h^2-(x_{i\nu}^2+x_{j\nu}^2+h x_{i\nu}x_{j\nu}),&\text{for the order }(i,j,\nu),\\
 n-h^2-(x_{i\nu}^2+x_{j\nu}^2-h x_{i\nu}x_{j\nu}),&\text{for the order }(i,\nu,j).
 \end{cases}
\]
The first form in parentheses is preserved by $M_+$ and the second by $M_-$. The opposite
choice breaks invariance. Indeed, the difference of the forms is $2h x_{i\nu}x_{j\nu}$, and
the product $x_{i\nu}x_{j\nu}$ changes under both substitutions, as one sees from~\Eq{Mpair}.
Now apply Lemma~\ref{pair}. In an orientation containing a vortex, this obstruction occurs for
every cyclic order by Lemma~\ref{order}.
\end{rem}

\subsection{Restriction to the normal form and intersection of the rings}

\begin{defn}[Coefficients in a symmetric basis]\label{def:G}
Let $m=\lfloor n/2\rfloor$. Set $e_0=1$ and let $e_j(t_1,\ldots,t_m)$ denote the elementary
symmetric polynomial $\sum_{1\le a_1<\cdots<a_j\le m} t_{a_1}\cdots t_{a_j}$. For a
vortex-free complete orientation $\Gamma$, define the polynomials $G_j=G_{j,\Gamma}$ on $\A$
by the expansion
\begin{equation}\label{G}
 \chi_\Gamma(t,X)=\sum_{j=0}^m(-t)^j(1+t)^{n-2j}G_{j,\Gamma}(X).
\end{equation}
\end{defn}

\begin{rem}[A triangular change of generators]\label{rem:triangular}
For any vortex-free complete orientation $\Gamma$, the polynomials $c_{r,\Gamma}$ and
$G_{j,\Gamma}$ of Definitions~\ref{def:U} and~\ref{def:G} are related by an invertible
triangular change of generators. More precisely, for each $1\le j\le m=\lfloor n/2\rfloor$,
the coefficient $c_{j,\Gamma}$ equals $(-1)^jG_{j,\Gamma}$ plus a linear combination of
$1,G_{1,\Gamma},\ldots,G_{j-1,\Gamma}$. To see this, observe that
$c_{0,\Gamma}=c_{n,\Gamma}=1$ and $c_{r,\Gamma}=c_{n-r,\Gamma}$. Indeed, $\det\matU(X)=1$, and
transposing the matrix in~\Eq{chi} gives $\chi_\Gamma(t,X)=t^n\chi_\Gamma(1/t,X)$. The
polynomials $(-t)^j(1+t)^{n-2j}$ have the same symmetry and their lowest-degree terms are
$(-1)^jt^j$. Thus they form a basis of the space of polynomials $f$ of degree at most $n$
satisfying $f(t)=t^nf(1/t)$. This space has dimension $m+1$ because it suffices to specify the
coefficients of $1,t,\ldots,t^m$. Hence the expansion~\Eq{G} exists, is unique, and gives
$G_0=1$. Comparing coefficients of $t^j$ gives the stated formula.
\end{rem}

\Needspace{9\baselineskip}
\begin{lem}[Homogeneous restrictions of the generators]\label{gens}
Let $\Gamma$ be a vortex-free complete orientation and put $m=\lfloor n/2\rfloor$. For the
polynomials $G_{j,\Gamma}$ and $e_j$ of Definition~\ref{def:G} and any placement of the blocks
of $Z(\xi)$ from Definition~\ref{def:normal}, we have
\[
 G_{j,\Gamma}(Z(\xi))=e_j(\xi_1^2,\ldots,\xi_m^2)
 \qquad(0\le j\le m).
\]
For even $n$, on the whole space $\A$ we have $G_{m,\Gamma}(X)=\pi(X)^2$.
\end{lem}
\begin{proof}
Place the block $\xi_a J$ on the ordered pair of axes $(p_a,q_a)$ for each $1\le a\le m$. In
the standard placement, $p_a=2a-1$ and $q_a=2a$. Although $Z(\xi)$ may lie outside the orthant
of $\Gamma$, we evaluate the polynomial in~\Eq{chi} using the previously chosen cut $\vv$.

Put $U=\matU(Z(\xi))$. If the row index belongs to $\{p_a,q_a\}$ and the column index to a
different pair $\{p_b,q_b\}$, the corresponding entry of $U$ vanishes. On each pair, in the
order in which its axes occur in $\vv$, the matrix $U$ has the form
\[
 \begin{pmatrix}1&\pm\xi_a\\0&1\end{pmatrix}.
\]
The sign depends on which of the axes $p_a,q_a$ comes first. Grouping the rows and columns of
each pair together gives a block diagonal matrix. Each two-dimensional block contributes to
the determinant of $U+tU\tr$ a factor $(1+t)^2-t\xi_a^2$. For odd $n$, the remaining axis
contributes $1+t$. Thus
\[
 \chi_\Gamma(t,Z(\xi))=(1+t)^{n-2m}
              \prod_{a=1}^m\bigl((1+t)^2-t\xi_a^2\bigr).
\]
Expanding the product and comparing with~\Eq{G} gives the first formula. For $n=2m$ and
arbitrary $X$, substitute $t=-1$ into~\Eq{G} and~\Eq{chi}. We obtain
\[
 G_{m,\Gamma}(X)=\det\bigl(\matU(X)-\matU(X)\tr\bigr)
                =\det(-X)=\pi(X)^2.\qedhere
\]
\end{proof}

\Needspace{10\baselineskip}
\begin{lem}[Compatible subtraction on the normal form]\label{subtract}
Let $\Gamma$ be a complete orientation, and suppose that the graph on all $n$ vertices with
edge set $E$ is connected. Fix a placement of the blocks of the normal form $Z(\xi)$ of
Definition~\ref{def:normal}. Let $\mathcal B$ be a subalgebra of the intersection $L_E$ of
Definition~\ref{def:rings}. Suppose that for every nonzero $P\in L_E$ with lowest-degree
nonzero homogeneous part $P_d$ there exists $Q\in\mathcal B$ such that
\[
              Q(Z(\xi))=P_d(Z(\xi))\qquad\text{for all }\xi\in\R^{\lfloor n/2\rfloor}.
\]
Then $L_E=\mathcal B$.
\end{lem}
\begin{proof}
By Corollary~\ref{inject} the polynomial $P_d(Z(\xi))$ is the lowest-degree nonzero
homogeneous part of $P(Z(\xi))$. Hence passing from $P$ to $P-Q\in L_E$ reduces by exactly one
the number of nonzero homogeneous parts of the \emph{restriction to the normal form}. After
finitely many steps the restriction of the remainder vanishes. By the same corollary the
remainder itself is zero. Thus $P$ is a sum of elements of $\mathcal B$.
\end{proof}

\begin{defn}[The ring of generators of a vortex-free orthant]\label{def:cgamma}
For a vortex-free complete orientation $\Gamma$ and $m=\lfloor n/2\rfloor$ set
\[
 C_\Gamma=
 \begin{cases}
 \R[c_{1,\Gamma},\ldots,c_{m,\Gamma}],&n=2m+1,\\
 \R[c_{1,\Gamma},\ldots,c_{m-1,\Gamma},\pi],&n=2m .
 \end{cases}
\]
These are the rings in the first row of the table in Theorem~\ref{main}. By
Remark~\ref{rem:triangular} we may replace all the $c_{j,\Gamma}$ in either list by the
$G_{j,\Gamma}$ with the same indices.
\end{defn}

\Needspace{12\baselineskip}
\begin{thm}[Intersection over adjacent pairs]\label{chain}
Let $\Gamma$ be a vortex-free complete orientation and $(v_1,\ldots,v_n)$ any cut of its
proper cyclic order. Then the rings of Definitions~\ref{def:rings} and~\ref{def:cgamma}
satisfy
\begin{equation}\label{chainformula}
 \boxed{\quad R_\Gamma
 =\bigcap_{a=1}^{n-1}\mathcal R_{v_a v_{a+1}}
 = C_\Gamma .\quad}
\end{equation}
\end{thm}
\begin{proof}
Denote the middle ring in~\Eq{chainformula} by $L$. Lemma~\ref{allpairs} and
Corollary~\ref{pfpair} give $C_\Gamma\subseteq R_\Gamma\subseteq L$. We prove
$L\subseteq C_\Gamma$. The chain of $n-1$ pairs is connected, so for $L$ we may apply
Lemma~\ref{lowest} and Corollary~\ref{inject}.

Take a nonzero $P\in L$ and its lowest-degree part $P_d$. For odd $n$, in the normal form
$Z(\xi)$ we may change the sign of any $\xi_a$ by reflecting one axis in its block together
with the axis corresponding to the zero row and column. For even $n$ we may simultaneously
change the signs of any two parameters. All these transformations lie in $\SO(n)$. Thus for
odd $n$ the symmetric polynomial $P_d(Z(\xi))$ can be expressed in the elementary symmetric
polynomials $e_j$ in the squares $\xi_a^2$. For even $n$ the exponents of each monomial all
have the same parity. From the sum of terms with all exponents odd, factor out
$\pi(Z(\xi))=\pm\prod_a\xi_a$. Both remaining symmetric polynomials can be expressed in terms
of the same $e_j$, with $e_m=\pi(Z(\xi))^2$.

Replace $e_j$ by $G_j(X)$ from Lemma~\ref{gens} and $\pi(Z(\xi))$ by $\pi(X)$. This gives
$Q\in C_\Gamma$ with the exact equality $Q(Z(\xi))=P_d(Z(\xi))$. Lemma~\ref{subtract} applied
to $\mathcal B=C_\Gamma$ yields $L=C_\Gamma$, proving~\Eq{chainformula}.
\end{proof}
\begin{cor}[A spanning tree suffices]\label{tree}
Let $\Gamma$ be a vortex-free complete orientation and $E$ the edge set of any spanning tree
on its vertices. Then the rings of Definitions~\ref{def:rings} and~\ref{def:cgamma} satisfy
\[
 \bigcap_{\{i,j\}\in E}\mathcal R_{ij}=R_\Gamma=C_\Gamma .
\]
\end{cor}
\begin{proof}
Let $L$ be the intersection over the edges of the tree. By Lemma~\ref{allpairs} and
Corollary~\ref{pfpair} we have $C_\Gamma\subseteq R_\Gamma\subseteq L$. Since the tree is
connected, Lemma~\ref{lowest} and Corollary~\ref{inject} apply to $L$ even when
$C_k(\tau,h)\ne C_\ell(\tau,h)$ for some pair. Thus the construction of
$Q(Z(\xi))=P_d(Z(\xi))$ in the proof of Theorem~\ref{chain} and Lemma~\ref{subtract} give
$L=C_\Gamma$.
\end{proof}

The same generators occur in Bondal's description of the polynomial Poisson
center~\cite[Theorem 5.1]{Bo}. Equality~\Eq{chainformula} concerns a fixed orthant. If a piece
containing a vortex is reachable from a piece in this orthant, transport between branches
imposes further restrictions, as we show in Section~\ref{sec:finish}.

\Needspace{9\baselineskip}
\section{Intersections of pair rings in the presence of a vortex}\label{sec:vortex}
The pair rings are defined for a fixed orientation, but the identities of Lemma~\ref{pair}
hold on the entire space of matrices. In particular, we may set some coordinates to zero even
when this takes the matrix outside the original orthant.

\begin{defn}[Polynomials on a triangle and a quadruple]\label{def:four}
Label four distinct vertices $1,2,3,4$ so that $1\to2\to3\to1$. For this triangle and this
ordered quadruple put
\[
 \begin{aligned}
 M&=x_{12}^2+x_{13}^2+x_{23}^2+x_{12}x_{13}x_{23},\\
 \pi_4&=x_{12}x_{34}-x_{13}x_{24}+x_{14}x_{23}.
 \end{aligned}
\]
Here $\pi_4$ is the Pfaffian of the principal submatrix in the order $(1,2,3,4)$.
\end{defn}

\Needspace{14\baselineskip}
\begin{lem}[Restriction to a coordinate block]\label{block}
Let $\Gamma$ be a complete orientation on $n$ vertices, let $E$ be any set of unordered pairs
of these vertices, and let $P\in L_E$ in the notation of Definition~\ref{def:rings}. Choose
any vertex set $I$ with $|I|\ge3$ and denote its complement by $I^c$.

For arbitrary skew-symmetric matrices $A,C$ indexed by $I,I^c$, respectively, let $A\oplus C$
denote the matrix with these principal submatrices and with $x_{ij}$ equal to zero for
$i\in I$ and $j\in I^c$. Write
\[
          P(A\oplus C)=\sum_\beta f_\beta(A)C^\beta ,
\]
where $C^\beta$ are monomials in the independent entries of $C$. Then for every $\beta$ and
every pair $\{i,j\}\in E$ with $i,j\in I$ the polynomial $f_\beta$ belongs to the ring
$\mathcal R_{ij}$ of the induced orientation on $I$.
\end{lem}
\begin{proof}
Fix such a pair and order it in the direction of the arrow $i\to j$. By Lemma~\ref{pair} the
condition $P\in L_E$ implies $P\circ\Bpair{ij}=P$. For each $\nu\notin I$, the column $w_\nu$
of Definition~\ref{def:B} is zero for the matrix $A\oplus C$. Hence, by~\Eq{Mpair}
and~\Eq{outside}, under $A\oplus C\mapsto\Bpair{ij}(A\oplus C)$ the cross-block entries remain
zero and the block $C$ is fixed. The action on the block $A$ is the substitution for the same
pair in the orientation on $I$. Denoting it by $B$ in this proof, we obtain
\[
 \sum_\beta f_\beta(B(A))C^\beta=P\bigl(\Bpair{ij}(A\oplus C)\bigr)
   =P(A\oplus C)=\sum_\beta f_\beta(A)C^\beta .
\]
Comparing coefficients gives $f_\beta\circ B=f_\beta$ for every $\beta$. By Lemma~\ref{pair}
this proves the claim.
\end{proof}

\Needspace{10\baselineskip}
\begin{lem}[Labeling the vertices of a directed triangle]\label{cyctype}
Let $\Gamma$ be a complete orientation on $n\ge4$ vertices. Fix a vortex on the vertices
$1,2,3,4$, where $1\to2\to3\to1$ and vertex $4$ is a common source or sink for $1,2,3$. The
following statements hold.
\begin{enumerate}\setlength{\itemsep}{2pt}
\item Under any cyclic relabeling of $1,2,3$, for each of the pairs $12,23,31$ all columns on
the quadruple $\{1,2,3,4\}$ have type $M_+$ in the sense of Definitions~\ref{def:pairtype}
and~\ref{def:B}.
\item For each vertex distinct from $1,2,3,4$, labeled $5$, there is a cyclic relabeling of
$1,2,3$ such that for both pairs $12,23$ all columns on the five vertices $\{1,2,3,4,5\}$ have
type $M_+$.
\end{enumerate}
In other words, in the second case we may choose the labels so that neither of the paths
$1\to5\to2$ and $2\to5\to3$ occurs.
\end{lem}
\begin{proof}
For an arrow $i\to j$ of the triangle, a path $i\to\nu\to j$ cannot pass through the third
vertex of the triangle or through the common source or sink $4$. By~\Eq{Mpair} this proves
part~1.

Now choose any fifth vertex. Mark the vertices $v$ of the triangle for which $v\to5$ with a
plus sign and the others with a minus sign. If all signs agree, any cyclic labeling works.
Otherwise, as we traverse the triangle, exactly one edge goes from a plus to a minus. Only for
this edge does column $5$ have type $M_-$. Relabel the triangle so that this edge is $3\to1$.
For the pairs $12,23$ column $5$ now has type $M_+$, and part~1 applies to the other columns.
\end{proof}

\Needspace{13\baselineskip}
\begin{lem}[Independence of the restriction from two variables]\label{twoslice}
Let $n\in\{4,5\}$ and let $\Gamma$ be a complete orientation on $n$ vertices. Suppose that the
vertices $1,2,3,4$ form a vortex with directed triangle $1\to2\to3\to1$ and common source or
sink $4$. For $n=5$ assume the labeling of part~2 of Lemma~\ref{cyctype}, so that on these
five vertices there are no paths $1\to\nu\to2$ or $2\to\nu\to3$.

Suppose that the polynomial $P\in\R[x_{ij}\mid 1\le i<j\le n]$ belongs to the intersection
$\mathcal R_{12}\cap\mathcal R_{23}\cap\mathcal R_{31}$ of the three pair rings defined for
$\Gamma$ in Definition~\ref{def:rings}. Then
\[
 \begin{aligned}
  n=4:\quad &\left.P\right|_{x_{12}=x_{23}=0}
                  \in\R[x_{31},x_{24}],\\[4pt]
  n=5:\quad &\left.P\right|_{\substack{x_{12}=x_{23}=0\\x_{15}=x_{35}=x_{45}=0}}
                  \in\R[x_{31},x_{24},x_{25}].
 \end{aligned}
\]
In other words, in both cases setting the indicated variables to zero gives a polynomial
independent of both $x_{14}$ and $x_{34}$.
\end{lem}
\begin{proof}
For each of the two values of $n$, consider matrices satisfying the equalities in the
corresponding line of the formula. We show that, with $x_{31},x_{24}$ and, for $n=5$, also
$x_{25}$ held fixed, the restriction of $P$ is invariant under two transformations of the
column $(x_{34},x_{14})\tr$. By Lemma~\ref{pair} the original polynomial is fixed by all three
substitutions $\Bpair{12},\Bpair{23},\Bpair{31}$ of Definition~\ref{def:B} and by their
inverses.

\emph{First transformation.} For the pair $31$ the only potentially nonzero column has index
$4$ and equals $(x_{34},x_{14})\tr$. Indeed, $x_{32}=x_{12}=0$ and, in the five-vertex case,
$x_{35}=x_{15}=0$. Hence all correction terms~\Eq{add} vanish, including after cancellation at
$x_{31}=0$. By part~1 of Lemma~\ref{cyctype} the substitution $\Bpair{31}$ acts on column $4$
by $M_+(x_{31})$ and fixes the remaining independent coordinates.

\emph{Second transformation.} Consider the composition
\[
   (\Bpair{12})^{-1}\circ\Bpair{23}\circ\Bpair{12}.
\]
By Lemma~\ref{cyctype} all columns for both pairs $12,23$ have type $M_+$. Hence in each
substitution the correction terms~\Eq{add} vanish because $\det M_+=1$. On the triangle the
first substitution takes the triple $(x_{12},x_{23},x_{31})=(0,0,x_{31})$ to $(0,x_{31},0)$,
the second fixes this triple, and the third restores the original triple. Thus at the first
and last stages the matrices for the pair $12$ are $M_+(0)=J$ and $J^{-1}$, respectively.

For each $\nu\in\{4,\ldots,n\}$, track the three entries of column $\nu$. The first
substitution acts by
\[
 (x_{1\nu},x_{2\nu},x_{3\nu})\longmapsto
 (x_{2\nu},-x_{1\nu},x_{3\nu}).
\]
The second acts on the last two coordinates by $M_+(x_{31})$. The third returns $x_{2\nu}$ to
its original position. Since $(-x_{1\nu},x_{3\nu})\tr=J^{-1}(x_{3\nu},x_{1\nu})\tr$, the
entire composition acts on $(x_{3\nu},x_{1\nu})\tr$ by the matrix
\[
                   J M_+(x_{31})J^{-1}=M_-(x_{31}).
\]
For $\nu=5$ the column being transformed is zero. Thus in both cases the composition preserves
the prescribed zeros and changes only the pair $(x_{34},x_{14})$.

\emph{Comparing the two conditions.} Regard the restriction of $P$ as a polynomial in
$x_{34},x_{14}$ over the field $F=\R(x_{31},x_{24})$ for $n=4$ or $F=\R(x_{31},x_{24},x_{25})$
for $n=5$. By part~4 of Lemma~\ref{pair} applied to a single column, the invariants of
$M_+(x_{31})$ and $M_-(x_{31})$ form the rings $F[q_+]$ and $F[q_-]$, respectively, where
\[
 q_\pm=x_{34}^2+x_{14}^2\ \pm\ x_{31}x_{34}x_{14}.
\]
Indeed, the product of the two eigenvector coordinates of a column equals $q_\pm$, and the
coefficient of $q_\pm^a$ is recovered as the coefficient of $x_{34}^{2a}$ after setting
$x_{14}=0$. Thus the field $F$ suffices for these coefficients.

An invertible linear transformation over $F$ takes the pair $q_+,q_-$ to $x_{34}^2+x_{14}^2$
and $x_{34}x_{14}$. Their Jacobian determinant with respect to $x_{34},x_{14}$ is
$2(x_{34}^2-x_{14}^2)$, which is not identically zero. Hence $q_+,q_-$ are algebraically
independent over $F$, so $F[q_+]\cap F[q_-]=F$. The remaining coefficient is the value of the
restriction at $x_{34}=x_{14}=0$ and is therefore polynomial in the remaining coordinates. The
resulting polynomial identity also holds at $x_{31}=0$.
\end{proof}

\Needspace{6\baselineskip}
\begin{lem}[Intersection of three pair rings on four vertices]\label{tri4}
Let $\Gamma$ be a complete orientation on four vertices with $1\to2\to3\to1$, where vertex $4$
is a common source or sink for $1,2,3$. Then the pair rings of Definition~\ref{def:rings} and
the polynomials of Definition~\ref{def:four} satisfy
\[
              \mathcal R_{12}\cap\mathcal R_{23}\cap\mathcal R_{31}
                         =\R[M,\pi_4].
\]
\end{lem}
\begin{proof}
For each of the three pairs all columns have type $M_+$ by Lemma~\ref{cyctype}. If $i\to j$ is
an arrow of the triangle and $\nu$ is its third vertex, then
\[
 M=x_{ij}^2+x_{i\nu}^2+x_{j\nu}^2+x_{ij}x_{i\nu}x_{j\nu}.
\]
The last three terms form a quadratic form in $x_{i\nu},x_{j\nu}$ preserved by $M_+(x_{ij})$.
Hence $M$ belongs to all three rings by Lemma~\ref{pair}, and $\pi_4$ belongs to them by
Corollary~\ref{pfpair}.

\emph{Why it suffices to set $x_{12}=x_{23}=0$.} We show that a polynomial in the intersection
is uniquely determined by its restriction to this subspace. Consider the open set
$|x_{12}|<2$. For the pair $12$ the family~\Eq{cayley} fixes $x_{12}$ and allows us to move
$(x_{13},x_{23})$ along the entire ellipse
\[
 x_{13}^2+x_{12}x_{13}x_{23}+x_{23}^2=\mathrm{const}.
\]
Indeed, the roots of $\lambda^2-x_{12}\lambda+1=0$ are nonreal complex conjugates. In the
eigenvector coordinates of Definition~\ref{def:rings} the form on the left is the squared
modulus of $\lambda x_{13}+x_{23}$. The multiplier $(1+\tau\lambda)/(1+\tau\bar\lambda)$, as
$\tau$ ranges over the reals with the limiting value at $\tau\to\infty$ included, covers the
unit circle. This also follows from the inverse formula
$\tau=(1-\eta)/(\eta\bar\lambda-\lambda)$, which gives a real number whenever $|\eta|=1$ and
$\eta\ne\lambda/\bar\lambda$.

We can thus arrange that $x_{23}=0$. If both coordinates already vanish, we can omit the first
step. When $x_{23}=0$, the family~\Eq{cayley} for the pair $23$ acts by ordinary rotations on
$(-x_{12},-x_{13})$ and allows us to achieve $x_{12}=0$ as well. By Lemma~\ref{family} the
value of the polynomial is preserved at each step, including at the limiting point by
continuity. Thus two polynomials in the intersection that agree when $x_{12}=x_{23}=0$ agree
on the indicated open set and hence on all of $\mathcal A_4$.

\emph{Recovering the polynomial.} Let $P$ belong to the intersection
$\mathcal R_{12}\cap\mathcal R_{23}\cap\mathcal R_{31}$. By Lemma~\ref{twoslice}, setting
$x_{12}=x_{23}=0$ leaves a polynomial in $x_{31},x_{24}$. The substitution $(\Bpair{12})^2$
preserves this subspace and reverses the signs of both coordinates since $M_+(0)^2=-I_2$. Thus
for every monomial $x_{31}^a x_{24}^b$ with nonzero coefficient the sum $a+b$ is even. On this
subspace we have
\[
 M=x_{31}^2,\qquad \pi_4=x_{31}x_{24},\qquad
 x_{31}^a x_{24}^b=M^{(a-b)/2}\pi_4^b\quad(x_{31}\ne0).
\]
Multiplying by a sufficiently high power $M^N$ clears all negative exponents. This yields
$M^NP=F(M,\pi_4)$ for some $F\in\R[z,w]$, first on $x_{12}=x_{23}=0$ by polynomiality, then on
all of $\mathcal A_4$ by the uniqueness just proved.

Choose the least integer $N\ge0$ for which such a representation exists. At
$x_{12}=x_{13}=x_{23}=-3$ we have $M=0$, and $\pi_4$ takes every real value as $x_{34}$
varies. If $N>0$, then $F(0,w)\equiv0$, so $z\mid F(z,w)$. Canceling $M$ contradicts the
minimality of $N$. Hence $P\in\R[M,\pi_4]$.
\end{proof}

\Needspace{10\baselineskip}
\begin{thm}[Local classification using a triangle]\label{vortex}
Let $\Gamma$ be a complete orientation on $n\ge4$ vertices. Fix a vortex consisting of a
directed triangle on the vertex set $T$ and a common source or sink for $T$. For each
$\nu\notin T$ choose an arbitrary vertex $j_\nu\in T$. Let $E$ consist of the three unordered
pairs within $T$ and all pairs $\{\nu,j_\nu\}$ with $\nu\notin T$. For every such choice the
rings of Definition~\ref{def:rings} satisfy
\[
 L_E=R_\Gamma=
 \begin{cases}\R[\pi],& n\text{ even},\\ \R,&n\text{ odd}.\end{cases}
\]
\end{thm}
\begin{proof}
Label the vertices of the vortex $1,2,3,4$ so that $1\to2\to3\to1$ and $T=\{1,2,3\}$. For even
$n$ this convention does not affect the ring $\R[\pi]$, since a permutation of the vertices
can change the Pfaffian only by a sign.

The graph with edge set $E$ is connected. By Lemma~\ref{lowest}, for every nonzero $P\in L_E$
the lowest-degree nonzero homogeneous part $P_d$ is invariant under $\SO(n)$. By
Corollary~\ref{inject}, for any placement of the blocks of the normal form of
Definition~\ref{def:normal}, the polynomial $P_d(Z(\xi))$ is nonzero and symmetric in
$\xi_1,\ldots,\xi_m$, where $m=\lfloor n/2\rfloor$.

\emph{Even $n$.} Apply Lemma~\ref{block} to $I=\{1,2,3,4\}$. Since all three pairs of the
triangle belong to $E$, Lemma~\ref{tri4} shows that each coefficient $f_\beta$ in the
expansion in the variables of the complementary block belongs to $\R[M,\pi_4]$. Place the
first two blocks of the normal form on the pairs $(1,4)$ and $(2,3)$, setting $x_{14}=\xi_1$
and $x_{23}=\xi_2$. Place the remaining blocks outside the quadruple. By
Definition~\ref{def:four} we have $M=\xi_2^2$ and $\pi_4=\xi_1\xi_2$. Therefore
\[
 P(Z(\xi))\in\R[\xi_2^2,\xi_1\xi_2,\xi_3,\ldots,\xi_m].
\]
In every monomial on the right, the exponent of $\xi_2$ is at least the exponent of $\xi_1$.
The same holds for every monomial of $P_d(Z(\xi))$. Symmetry under interchange of
$\xi_1,\xi_2$ gives the reverse inequality, and arbitrary permutations show that all exponents
in each monomial are equal. Homogeneity leaves just one monomial $c(\xi_1\cdots\xi_m)^a$.

Since $\pi(Z(\xi))=\pm\xi_1\cdots\xi_m$, we obtain $P_d(Z(\xi))=c'\pi(Z(\xi))^a$. Both sides
are invariant under the action of $\SO(n)$ on matrices, and every skew-symmetric matrix can be
brought to this normal form by an element of $\SO(n)$, as in the proof of
Corollary~\ref{inject}. Hence $P_d=c'\pi^a$ on all of $\A$. By Corollary~\ref{pfpair} we may
subtract this polynomial from $P$ and remain in $L_E$. Exactly one homogeneous part
disappears. Repeating the argument gives $P\in\R[\pi]$.

\emph{Odd $n$.} In this case $n\ge5$. Choose any fifth vertex and label the triangle as in
part~2 of Lemma~\ref{cyctype}. Apply Lemma~\ref{block} to $I=\{1,2,3,4,5\}$. On these five
vertices retain only $x_{14}=\xi_1$ and $x_{25}=\xi_2$, setting all other independent entries
to zero. Place the remaining blocks of the normal form outside these five vertices. The zero
axis has index $3$.

On these five vertices all the vanishing conditions of Lemma~\ref{twoslice} hold. By that
lemma each coefficient $f_\beta$ is independent of $x_{14}$ after this substitution. Therefore
$P(Z(\xi))$ and its lowest-degree part $P_d(Z(\xi))$ are independent of $\xi_1$. By symmetry
$P_d(Z(\xi))$ is independent of every parameter. Thus every nonzero element of $L_E$ has
lowest degree zero. Applying this assertion to $P-P(0)$ gives $P=P(0)$.

Finally, $R_\Gamma\subseteq L_E$, and the constants and, for even $n$, the Pfaffian belong to
every pair ring by Corollary~\ref{pfpair}. This proves the equality for the full intersection
as well.
\end{proof}

\Needspace{15\baselineskip}
\section{Transport along a component and boundary values}\label{sec:finish}
\begin{lem}[Uniqueness of the representation]\label{unique}
Let $\Gamma$ be a vortex-free complete orientation and set $m=\lfloor n/2\rfloor$. Consider
the following lists according to the parity of $n$.
\[
 \begin{array}{ll}
 c_{1,\Gamma},\ldots,c_{m,\Gamma} & (n=2m+1),\\
 c_{1,\Gamma},\ldots,c_{m-1,\Gamma},\pi & (n=2m).
 \end{array}
\]
The polynomials in the chosen list are algebraically independent over $\R$. The same is true
if we replace each $c_{j,\Gamma}$ by $G_{j,\Gamma}$ from Definition~\ref{def:G}. Thus, for
either choice of generators, every element of $C_\Gamma$ from Definition~\ref{def:cgamma} has
a unique representation.
\end{lem}
\begin{proof}
First consider the lists with $G_{j,\Gamma}$. For odd $n$ it suffices to consider the
restriction to $Z(\xi)$. By Lemma~\ref{gens}, on the normal form we obtain the elementary
symmetric polynomials $e_1,\ldots,e_m$ in the variables $\xi_a^2$, which are algebraically
independent. For even $n$, split any putative relation into its even and odd parts in the last
variable $\pi(Z(\xi))=\pm\prod_a\xi_a$. Reversing the sign of one $\xi_a$ shows that the two
parts vanish separately. After we factor one copy of $\pi(Z(\xi))$ out of the odd part, both
parts give relations among $e_1,\ldots,e_m$, since $\pi(Z(\xi))^2=e_m$. Thus both original
polynomials vanish identically. The change to the coefficients $c_{j,\Gamma}$ is invertible by
Remark~\ref{rem:triangular}.
\end{proof}

\begin{proof}[Completion of the proof of Theorem~\ref{main}]
Fix a component $I$ of the transition graph. For each $S\in I$, Lemma~\ref{pair} gives
$P_S\in R_{\Gamma(S)}$. We choose an initial piece $S_*$ as follows.

If $I$ has a piece containing a vortex, choose any such piece as $S_*$. By
Theorem~\ref{vortex} its branch is constant for odd $n$ and is a polynomial in $\pi$ for even
$n$. In this case the list $\mathbf c_S$ is empty throughout the component.

If $I$ has no piece containing a vortex, choose $S_*$ arbitrarily. By Theorem~\ref{chain} we
have $P_{S_*}\in C_{\Gamma(S_*)}$. Along every edge of the component, the coefficients in
$\mathbf c_S$ are carried to the corresponding coefficients at the other endpoint by
Lemma~\ref{pencil}. Indeed, an open transition provides a matrix satisfying the hypothesis of
that lemma.

In both cases apply Lemma~\ref{transport} along any path from $S$ to $S_*$. For odd $n$ the
representation $P_{S_*}=R_I(\mathbf c_{S_*})$ gives $P_S=R_I(\mathbf c_S)$ on every piece. For
even $n$ write $P_{S_*}=R(\pi,\mathbf c_{S_*})$. Each mutation reverses the sign of $\pi$ by
Lemma~\ref{pf}, and this identity on the open orthant extends to the polynomial substitution.
Thus for a path of length $q$ we have
\[
             P_S=R((-1)^q\pi,\mathbf c_S).
\]
If there is a two-coloring $\ell$, then $q\equiv\ell(S)-\ell(S_*)\pmod 2$. Setting
$R_I(u,\mathbf z)=R((-1)^{\ell(S_*)}u,\mathbf z)$ gives the desired representation.

If there is no two-coloring, some closed walk of odd length starts at $S_*$. Otherwise the
parity of the length of a path to $S_*$ would give a two-coloring. Transport along this closed
walk and uniqueness of the representation by Lemma~\ref{unique} give
$R(u,\mathbf z)=R(-u,\mathbf z)$. For an empty list $\mathbf z$, uniqueness follows because
$\pi$ is nonconstant. Consequently, $R(u,\mathbf z)=R_I(u^2,\mathbf z)$ for some polynomial
$R_I$, completing the proof.
\end{proof}

\Needspace{17\baselineskip}
\begin{cor}[Converse and boundary values]\label{boundary}
Let $\mathcal S$ be an admissible partition of $\A$. For each component $I$ of the transition
graph choose any polynomial $R_I$ in the number of arguments specified in Theorem~\ref{main}.
For even $n$ fix a two-coloring of each component that admits one. Define the branches $P_S$
by the formulas of Theorem~\ref{main} and put $F(X)=P_S(X)$ for $X\in S$.

Then $F$ is an invariant if and only if the following condition holds. For any
$S,S'\in\mathcal S$ and any vertex $k$ for which there is no open transition
$S\xrightarrow{k}S'$, we have
\[
        P_S(X)=P_{S'}(\mu_k X)
        \qquad\text{for all } X\in S\cap\mu_k^{-1}(S').
\]
If $F$ is continuous on $\A$, the condition holds automatically.
\end{cor}
\begin{proof}
Necessity follows from Definition~\ref{invariant}. Suppose there is an open transition
$S\xrightarrow{k}S'$. Then $S,S'$ lie in the same component. For even $n$, Lemma~\ref{pf}
shows that mutation changes the sign of the Pfaffian. If there is a two-coloring, the change
of color compensates for the sign change. Otherwise the formula uses $\pi^2$. If the list of
coefficients is nonempty, Lemma~\ref{pencil} applies to it. Thus
$P_S=P_{S'}\circ M_{\Gamma(S),k}$ holds on all of $\A$ as a polynomial identity. By
Definition~\ref{pieces} the piece $S$ lies in $\overline{O_{\Gamma(S)}}$, where
$M_{\Gamma(S),k}$ agrees with the mutation by Lemma~\ref{transport}. Hence the required
equality holds also at every boundary point with this transition. This leaves exactly the
cases specified in the statement.

In these cases both the point and its image are boundary points. Indeed, if there is no open
transition $S\xrightarrow{k}S'$, then
\[
 S\cap\mu_k^{-1}(S')\ \subseteq\ \partial S\cap\mu_k^{-1}(\partial S').
\]
To see this, let $X\in S$ and $\mu_k(X)\in S'$. If $X\in\Int S$, then the open neighborhood
$\mu_k(\Int S)$ of $\mu_k(X)$ would meet $\Int S'$ because $S'\subseteq\overline{\Int S'}$.
This would give an open transition. Interchanging $S$ and $S'$ and using the fact that $\mu_k$
is an involution also rules out $\mu_k(X)\in\Int S'$.

Finally, by Lemma~\ref{generic} the points for which both the point itself and its image under
$\mu_k$ lie in the interiors of pieces are dense in $\A$. If $F$ is continuous, the identity
$F\circ\mu_k=F$ extends from this dense set to the whole space.
\end{proof}

\clearpage
\section{Appendix. Semialgebraic pieces and essential walls}\label{sec:walls}

Suppose that within an open orthant an invariant is given by two distinct polynomials on
opposite sides of a smooth hypersurface. Which polynomials can define such a hypersurface? We
do not assume continuity of the invariant, so the difference between the two branches need not
even vanish on the boundary.

We first prove a result about invariant sets that requires no partition into pieces. We then
construct from the partition such a set containing every essential wall.
Theorem~\ref{walls:main} gives the resulting statement for piecewise polynomial invariants.

\subsection{Equations of invariant systems of hypersurfaces}

\begin{defn}[Smooth patches of hypersurfaces]\label{walls:reg}
For a polynomial $Q\in A_n$, let $\mathcal Z(Q)$ denote its zero set in $\A$. A \emph{smooth
patch} of the hypersurface $Q=0$ is any nonempty relatively open subset of its regular locus
\[
       \mathcal Z_{\mathrm{reg}}(Q)=\{X\in\A:Q(X)=0,\ \nabla Q(X)\ne0\}.
\]
Here and below we take the gradient with respect to the $N=n(n-1)/2$ independent matrix
entries. Irreducibility is understood over $\R$.
\end{defn}

\begin{lem}[Divisibility from vanishing on a smooth patch]\label{walls:div}
Let $Q\in A_n$ be irreducible. If $G\in A_n$ vanishes on a smooth patch of the hypersurface
$Q=0$, then $Q$ divides $G$ in $A_n$.
\end{lem}
\begin{proof}
Choose a point of the patch where the partial derivative of $Q$ with respect to some
coordinate, denoted by $z$, is nonzero. Denote the remaining coordinates by $y$. By the
implicit function theorem the patch contains a graph $z=\varphi(y)$ over a nonempty open
subset of $\R^{N-1}$.

If $Q$ does not divide $G$, then by Gauss's lemma $Q$ and $G$ are relatively prime in
$\R(y)[z]$. Clearing denominators in B\'ezout's identity gives
\[
       A(y,z)Q(y,z)+C(y,z)G(y,z)=D(y),\qquad 0\ne D\in\R[y],
\]
where $A,C$ are polynomials. Substituting $z=\varphi(y)$ gives $D(y)=0$ on a nonempty open
set, a contradiction.
\end{proof}

\Needspace{8\baselineskip}
\begin{lem}[A pair substitution with a constant multiplier]\label{walls:scalar}
Let $i\to j$ be an arrow of a complete orientation $\Gamma$, and let $B_d$ be the pair
substitution of Definition~\ref{def:B} for this arrow and orientation. If for some
$Q\in A_n\setminus\{0\}$, some integer $d>0$, and some scalar $c\in\R\setminus\{0\}$ we have
the polynomial identity
\[
                         Q\circ B_d=cQ,
\]
then $c=1$ and $Q\in\mathcal R_{ij}(\gamma_{ij})$.
\end{lem}
\begin{proof}
In the proof of Lemma~\ref{pair} only the comparison of coefficients changes. For each
monomial $u^\alpha v^\beta$ with nonzero coefficient in the expansion of $Q$ we obtain
\[
                 \lambda^{d(|\alpha|-|\beta|)}=c .
\]
Since $\lambda+\lambda^{-1}=x_{ij}$ is transcendental over $\R$, this is possible only when
$|\alpha|=|\beta|$. There is at least one such monomial, so $c=1$. Now apply part~4 of
Lemma~\ref{pair}.
\end{proof}

\Needspace{14\baselineskip}
\begin{lem}[Synchronization with finitely many labels]\label{walls:sync}
Fix a complete orientation $\Gamma$, an arrow $i\to j$ in it, and the mutation sequence
$\mu_i,\mu_j,\mu_i,\ldots$ of Definition~\ref{def:Y}. Suppose we are given a sequence of
complete orientations $\Gamma_0=\Gamma,\Gamma_1,\ldots$ with the following property. For every
integer $t\ge0$ there is a nonempty open set of initial matrices $X$ for which
\[
          Y(q)\in O_{\Gamma_q}\qquad(0\le q\le t).
\]
This set may depend on $t$. As in Lemma~\ref{return}, define the polynomial automorphisms
\[
 A_0=\id,\qquad A_{q+1}=M_{\Gamma_q,a_q}\circ A_q \qquad(q\ge0),
\]
where $a_q=i$ for even $q$ and $a_q=j$ for odd $q$. Assign to every even time $t$ an arbitrary
label $b(t)$ from a fixed finite set.

Then there exist even times $t_1<t_2$ and an integer $d>0$ such that
\[
           b(t_1)=b(t_2),\qquad A_{t_2}=A_{t_1}\circ B_d,
\]
where $B_d$ is constructed for the \emph{initial} orientation $\Gamma$ and the arrow $i\to j$.
\end{lem}
\begin{proof}
In the tuple used in the proof of Lemma~\ref{return}, replace the piece $S(t)$ by the label
$b(t)$. The quadrants and both counts of Definition~\ref{def:counts} up to time $t$ are
determined by the orientations $\Gamma_0,\ldots,\Gamma_t$. To apply Lemma~\ref{sync} for a
given $t$, choose a point in the open set realizing the first $t$ steps such that none of its
subsequent images has a zero off-diagonal entry. Such a point exists by the same Baire
category argument as in Lemma~\ref{generic}. The same choice of a recurrent tuple therefore
gives times $t_1,t_2$ with matching labels, quadrants, and parities of $m_\nu$ and with the
same positive increment $d$ for all $r_\nu$.

To compare $A_{t_1}$ and $A_{t_2}$ it suffices to use the open set corresponding to $t=t_2$.
On this set the calculation using Lemma~\ref{column} and formula~\Eq{reconstruct} in the proof
of Lemma~\ref{return} gives $A_{t_2}=A_{t_1}\circ B_d$ without any change. The equality
extends to all of $\A$ as a polynomial identity.
\end{proof}

\Needspace{10\baselineskip}
\begin{lem}[Return of the equation of a hypersurface]\label{walls:return}
Suppose that $B\subseteq\A$ satisfies
\[
 \mu_k(B)=B\quad(1\le k\le n),\qquad
 B\subseteq\bigcup_{a=1}^s \mathcal Z(Q_a),
\]
where $Q_1,\ldots,Q_s\in A_n$ are irreducible. Suppose that for some complete orientation
$\Gamma$ and some irreducible polynomial $Q\in A_n$, the set $B\cap O_\Gamma$ contains a
smooth patch of the hypersurface $Q=0$.

Then for each arrow $i\to j$ of $\Gamma$ there are an integer $d>0$ and a scalar
$c\in\R\setminus\{0\}$ such that $Q\circ B_d=cQ$ on all of $\A$. Here $B_d$ is the
substitution of Definition~\ref{def:B} for $\Gamma$ and this arrow.
\end{lem}
\begin{proof}
Fix an arrow $i\to j$. When we alternate $\mu_i,\mu_j$, the image of an entire patch of the
hypersurface may lie in a coordinate hyperplane. We therefore choose the mutation formulas on
open sets whose closures contain patches of $Q=0$.

\emph{Choosing the orientations.} Denote the given smooth patch by $W_0$ and put
$V_0=O_\Gamma$ and $\Gamma_0=\Gamma$. For each $t\ge0$ we construct a nonempty open set
$V_t\subseteq\A$ and a nonempty relatively open patch $W_t\subseteq W_0$ such that
\[
 W_t\subseteq\overline{V_t},\qquad
 Y(q)\in O_{\Gamma_q}\quad\text{for all }X\in V_t,\quad 0\le q\le t .
\]
At the next step, for each complete orientation $\Gamma'$ consider the open set
\[
          \{X\in V_t:Y(t+1)\in O_{\Gamma'}\}.
\]
\Needspace{8\baselineskip}
The union of these sets is dense in $V_t$ because $X\mapsto Y(t+1)$ is a homeomorphism and the
union of the open orthants is dense in $\A$. There are finitely many orientations. Hence the
closures of these sets cover $\overline{V_t}$ and in particular $W_t$. At least one closure
contains a nonempty relatively open subset $W_{t+1}$ of $W_t$. Indeed, a finite union of
relatively closed sets with empty relative interiors cannot cover $W_t$. Set
$\Gamma_{t+1}=\Gamma'$ for this choice of orientation and denote the corresponding open set by
$V_{t+1}$.

\emph{Transporting the equation.} Construct $A_t$ by the formulas of Lemma~\ref{walls:sync}.
On $V_t$ the maps $A_t$ and $X\mapsto Y(t)$ agree by the choice of orientations. By continuity
they also agree on $\overline{V_t}$. Since $W_t\subseteq B\cap\overline{V_t}$ and $B$ is
invariant, we have $A_t(W_t)\subseteq B$. Hence the polynomial $\prod_{a=1}^s(Q_a\circ A_t)$
vanishes on $W_t$.

By Lemma~\ref{walls:div} this polynomial is divisible by $Q$. The irreducible polynomial $Q$
divides one of the factors. Each factor is irreducible because $A_t$ is a polynomial
automorphism by Lemma~\ref{transport}. Thus for each $t$ we can choose an index
$b(t)\in\{1,\ldots,s\}$ and a scalar $c_t\ne0$ such that on all of $\A$ we have
\begin{equation}\label{walls:transport}
                    Q_{b(t)}\circ A_t=c_t Q .
\end{equation}

\emph{Recurrence of the equation.} Apply Lemma~\ref{walls:sync} with the labels $b(t)$ at even
times. We obtain $t_1<t_2$ and $d>0$ such that $b(t_1)=b(t_2)$. Denoting the common index by
$a$, we deduce from~\Eq{walls:transport} that
\[
 c_{t_2}Q=Q_a\circ A_{t_2}
     =Q_a\circ A_{t_1}\circ B_d=c_{t_1}Q\circ B_d .
\]
This proves the assertion with $c=c_{t_2}/c_{t_1}$.
\end{proof}

\Needspace{10\baselineskip}
\begin{thm}[Equations of invariant systems of hypersurfaces]\label{walls:inv}
Let $B\subseteq\A$ be invariant under every mutation and contained in the zero set of a
nonzero polynomial. Let $\Gamma$ be a complete orientation and $Q\in A_n$ an irreducible
polynomial such that $B\cap O_\Gamma$ contains a smooth patch of the hypersurface $Q=0$. Then
\[
                 Q\in R_\Gamma
                 =\bigcap_{i\to j\ \text{in }\Gamma}
                    \mathcal R_{ij}(\gamma_{ij}).
\]
\end{thm}
\begin{proof}
Factor the nonzero polynomial vanishing on $B$ into irreducible factors. Their zero sets cover
$B$. For each arrow $i\to j$, Lemma~\ref{walls:return} gives the identity $Q\circ B_d=cQ$, and
Lemma~\ref{walls:scalar} yields $Q\in\mathcal R_{ij}(\gamma_{ij})$. The intersection of these
rings is $R_\Gamma$ by Definition~\ref{def:rings}.
\end{proof}

\newpage
\subsection{Essential walls inside open orthants}

\begin{defn}[Semialgebraic sets and essential walls]\label{walls:def}
A subset of $\A$ is \emph{semialgebraic} if it can be defined by a finite Boolean combination
of polynomial equations and inequalities.

Suppose that $F$ is given by polynomials on the pieces of a finite partition of $\A$ into good
pieces. For each complete orientation $\Gamma$, let $\mathcal E_\Gamma$ be the set of points
$X\in O_\Gamma$ for which no single polynomial represents $F$ on any neighborhood of the
point. In other words, for $X\in O_\Gamma$ we have
\[
 X\notin\mathcal E_\Gamma\ \Longleftrightarrow\ \text{there exist a neighborhood $V$ of $X$ and $P\in A_n$ such that } F|_V=P|_V.
\]

An \emph{essential wall} in $O_\Gamma$ is a subset of $\mathcal E_\Gamma$ that is a smooth
patch of a hypersurface $Q=0$ in the sense of Definition~\ref{walls:reg}, with $Q\in A_n$
irreducible. We call the polynomial $Q$ the \emph{equation of the wall}. By
Lemma~\ref{walls:div} it is unique up to a nonzero constant factor.
\end{defn}

Thus subdividing a region on which a single polynomial formula holds does not by itself create
a wall. Two different polynomials may agree at every point of a wall.

\Needspace{7\baselineskip}
\begin{lem}[A common equation for the boundaries]\label{walls:cover}
Consider a finite partition of $\A$ into good pieces. If all pieces are semialgebraic or all
their boundaries are semialgebraic, then there is a nonzero polynomial $H\in A_n$ that
vanishes on the boundaries of all pieces of the refinement in Lemma~\ref{refinement}.
\end{lem}
\begin{proof}
Collect all nonzero polynomials in the conditions defining the pieces or their boundaries.
Outside the union of their zero sets, all the signs are locally constant. In the first case
membership in each piece is therefore locally constant. In the second case membership in its
boundary is locally constant. But the boundary of a good piece has empty interior, since
$\overline S=\overline{\Int S}$. In either case the union of the zero sets contains all
boundaries.

Take the product of the polynomials collected above and all $x_{ij}$ with $i<j$. Outside the
zero set of this product, every point lies both in the interior of an original piece and in an
open orthant. By the construction in Lemma~\ref{refinement}, it therefore lies in the interior
of a piece of the refinement.
\end{proof}

To apply Theorem~\ref{walls:inv} we need a set preserved by every mutation. We construct one
by grouping pieces according to the components of the transition graph and taking into account
the sign of the Pfaffian in the branch formula.

\Needspace{9\baselineskip}
\begin{lem}[An invariant set containing the essential walls]\label{walls:system}
Let $F$ be a piecewise polynomial invariant on an admissible partition $\mathcal S$. There is
a closed set $B\subseteq\A$ such that
\[
     \mu_k(B)=B\quad(1\le k\le n),\qquad
     \bigcup_\Gamma\mathcal E_\Gamma\ \subseteq\ B\
              \subseteq\ \bigcup_{S\in\mathcal S}\partial S .
\]
\end{lem}
\begin{proof}
Give each piece $S$ a label $\lambda(S)$ recording the component of the transition graph
containing $S$. If $n$ is even and the component admits a two-coloring, fix one such coloring
and include the color of the piece in its label. Let $\tau$ exchange the colors in the labels
that carry a color and fix all other labels. By Definition~\ref{graph}, on every open
transition $S\xrightarrow{k}S'$ we have $\lambda(S')=\tau(\lambda(S))$.

For each label $\lambda$ set
\[
 U_\lambda=\bigcup_{\lambda(S)=\lambda}\Int S,\qquad
 A_\lambda=\overline{U_\lambda},\qquad
 B=\bigcup_\lambda\partial A_\lambda .
\]
\Needspace{19\baselineskip}
By Lemma~\ref{generic}, the points in $U_\lambda$ whose images under $\mu_k$ lie in the
interior of some piece form a dense subset. Their images lie in $U_{\tau(\lambda)}$. By
continuity, $\mu_k(A_\lambda)\subseteq A_{\tau(\lambda)}$. Applying the same inclusion to
$\tau(\lambda)$ and using $\mu_k^2=\id$ gives equality. The homeomorphism $\mu_k$ takes the
boundary of a set to the boundary of its image. Thus $\mu_k(B)=B$.

The open sets $U_\lambda$ are pairwise disjoint. Hence each $U_\lambda$ lies in the interior
of $A_\lambda$ and is disjoint from the closures of all the other $U_{\lambda'}$. Thus $B$
misses the interior of every piece, proving the inclusion on the right.

For the other inclusion, the closed sets $A_\lambda$ cover $\A$ since
$S\subseteq\overline{\Int S}\subseteq A_{\lambda(S)}$. Their interiors are pairwise disjoint.
Indeed, if a nonempty open set $V\ne\varnothing$ lay in $A_\lambda\cap A_{\lambda'}$ for
$\lambda\ne\lambda'$, then $V\cap U_\lambda$ and $V\cap U_{\lambda'}$ would be open and dense
in $V$ and would therefore intersect.

Let $X\in O_\Gamma\setminus B$. Then $X$ belongs to exactly one $A_\lambda$. Since there are
finitely many labels, $X$ has a neighborhood $V\subseteq O_\Gamma$ disjoint from all the other
$A_{\lambda'}$. Every piece $S$ meeting $V$ has label $\lambda$ and orientation $\Gamma$,
since $S\subseteq A_{\lambda(S)}\cap\overline{O_{\Gamma(S)}}$. By Theorem~\ref{main} all such
pieces have the same branch polynomial. Hence $X\notin\mathcal E_\Gamma$.
\end{proof}

\Needspace{9\baselineskip}
\begin{lem}[Density of smooth patches]\label{walls:dense}
Suppose that $F$ is given by polynomials on the pieces of a finite partition of $\A$ into good
pieces. Assume $\mathcal E_\Gamma\subseteq \mathcal Z(H)$ for some nonzero $H\in A_n$. Then
every open ball $D\subseteq O_\Gamma$ meeting $\mathcal E_\Gamma$ contains an essential wall.
The equation of each such wall divides $H$.
\end{lem}
\begin{proof}
Among the nonzero polynomials vanishing on $D\cap\mathcal E_\Gamma$ choose a polynomial $L$ of
least degree. Such a choice is possible by the hypothesis on $H$. Since
$D\cap\mathcal E_\Gamma\ne\varnothing$, the polynomial $L$ is nonconstant. At least one of its
partial derivatives is not identically zero. Its degree is less than that of $L$, so it must
be nonzero at some point $X\in D\cap\mathcal E_\Gamma$.

Factor $L$ into irreducibles. Exactly one of the factors vanishes at $X$, and it occurs with
multiplicity one. Otherwise $\nabla L(X)=0$. Denote this factor by $Q$. By the implicit
function theorem there is a neighborhood $V\subseteq D$ of $X$ in which the zero sets of $L$
and $Q$ coincide and form a smooth graph separating $V$ into two connected open regions $V_+$
and $V_-$.

By the choice of $L$, at each point of either region $F$ is locally given by a single
polynomial. On any two overlapping open neighborhoods these polynomials agree identically. By
connectedness, on $V_+$ there is a single polynomial $P_+$, and on $V_-$ a single polynomial
$P_-$.

If $P_+=P_-$, the same polynomial would represent $F$ throughout $V$. Indeed, for every piece
$S$ meeting $V$ the set $\Int S\cap V$ is nonempty because $S\subseteq\overline{\Int S}$. It
contains a nonempty open subset off the graph, on which the branch $P_S$ agrees with the
common polynomial. This would give $X\notin\mathcal E_\Gamma$, contrary to the choice of $X$.

Thus $P_+\ne P_-$. Every neighborhood of each point of the graph meets both sides in nonempty
open sets. Hence the entire graph in $V$ lies in $\mathcal E_\Gamma$. Finally, the equation of
any essential wall divides $H$ by Lemma~\ref{walls:div}.
\end{proof}

\newpage
\begin{thm}[Equations of essential walls]\label{walls:main}
Let $n\ge3$ and let $F$ be an invariant given by polynomials on the pieces of a finite
partition of $\A$ into good pieces. Suppose that all pieces are semialgebraic or that all
their boundaries are semialgebraic. Fix a complete orientation $\Gamma$ and put
$m=\lfloor n/2\rfloor$.

The equation $Q$ of every essential wall in $O_\Gamma$ belongs to $R_\Gamma$. Up to nonzero
constant factors there are only finitely many such equations. The set $\mathcal E_\Gamma$ is
contained in the union of their zero sets. More explicitly, the following statements hold.
\begin{enumerate}
\item If $\Gamma$ is vortex-free, then, with the coefficients of Definition~\ref{def:U}, we have
\[
 Q\in
 \begin{cases}
   \R[c_{1,\Gamma},\ldots,c_{m,\Gamma}], & n=2m+1,\\
   \R[c_{1,\Gamma},\ldots,c_{m-1,\Gamma},\pi], & n=2m.
 \end{cases}
\]
\item If $\Gamma$ contains a vortex and $n$ is even, then $Q=\kappa(\pi-c)$ for some
$\kappa,c\in\R$ with $\kappa\ne0$. In particular, $\mathcal E_\Gamma$ lies in a union of
finitely many level sets of the Pfaffian.
\item If $\Gamma$ contains a vortex and $n$ is odd, then $\mathcal E_\Gamma=\varnothing$ and
$F$ is constant throughout $O_\Gamma$.
\end{enumerate}
\end{thm}
\begin{proof}
Refine the partition as in Lemma~\ref{refinement}. The set $\mathcal E_\Gamma$ remains
unchanged since it is defined in terms of the function $F$ itself. By Lemmas~\ref{walls:cover}
and~\ref{walls:system} there exist a nonzero polynomial $H$ and a set $B$ preserved by all
mutations such that
\[
                    \mathcal E_\Gamma\subseteq B\subseteq \mathcal Z(H).
\]
By Theorem~\ref{walls:inv} the equation of every essential wall in $O_\Gamma$ belongs to
$R_\Gamma$. By Lemma~\ref{walls:dense} each such equation divides $H$, proving finiteness of
the list. By the same lemma the union of the walls is dense in $\mathcal E_\Gamma$. Since the
list is finite, the union of the zero sets of these equations is closed and hence contains all
of $\mathcal E_\Gamma$.

In the vortex-free case apply Theorem~\ref{chain} and Definition~\ref{def:cgamma}. In the
presence of a vortex use Theorem~\ref{vortex}. If $n$ is even, then $Q$ is a polynomial in
$\pi$. Choose a point $X$ on the wall and put $c=\pi(X)$. Since $Q(X)=0$, the polynomial
$\pi-c$ divides $Q$. By irreducibility of $Q$ the quotient is constant.

If $n$ is odd, then $R_\Gamma=\R$, so there are no wall equations. Consequently,
$\mathcal E_\Gamma=\varnothing$. Since the open orthant is connected, $F$ is given by a single
polynomial on it. This polynomial agrees with the branch on any piece of the refinement whose
interior meets $O_\Gamma$, so it is constant by Theorem~\ref{main}.
\end{proof}

Theorem~\ref{walls:main} restricts the irreducible equations of walls. Additional inequalities
may be needed to specify the wall itself within the set $Q=0$. The theorem does not cover
boundaries between different orthants.

\section{Acknowledgements}
The role of the AI GPT-6.2 and 6.3 Astra in the creation of this paper is so significant that only the arxiv.org\`s policy regarding the inclusion of AI as a co-author prevents as from listing GPT-6.3 Astra as one of authors.

\end{document}